\documentclass[11pt]{article}
\usepackage[T1]{fontenc}
\usepackage[utf8]{inputenc}
\usepackage{amsmath,amssymb,amsthm,stmaryrd}
\usepackage[a4paper,margin=2.4cm]{geometry}
\usepackage{xcolor}
\usepackage[normalem]{ulem}
\usepackage{mdframed}

\newtheorem{theorem}{Theorem}[section]
\newtheorem{proposition}[theorem]{Proposition}
\newtheorem{lemma}[theorem]{Lemma}
\newtheorem{corollary}[theorem]{Corollary}
\theoremstyle{definition}
\newtheorem{definition}[theorem]{Definition}
\newtheorem{conjecture}[theorem]{Conjecture}

\newtheorem{question}[theorem]{Question}
\newtheorem{example}[theorem]{Example}
\theoremstyle{remark}
\newtheorem{remark}[theorem]{Remark}
\surroundwithmdframed[
  backgroundcolor=gray!8,
  linecolor=gray!8,
  linewidth=0pt,
  innertopmargin=2pt,
  innerbottommargin=2pt,
  innerleftmargin=8pt,
  innerrightmargin=8pt,
  skipabove=2pt,
  skipbelow=2pt
]{example}

\def\S{{\mathfrak S}}
\def\Det{{\rm Det}}
\def\Pfa{{\rm Pf}}
\def\Pf#1{\mathtt{PF}^{(#1)}}

\def\LS{\mathrm{SLS}}
\def\ELS{\mathrm{ESLS}}
\def\OLS{\mathrm{OSLS}}
\def\els{\mathrm{es\ell s}}
\def\ols{\mathrm{os\ell s}}
\def\NLS{\mathrm{NSLS}}
\def\NELS{\mathrm{NESLS}}
\def\NOLS{\mathrm{NOSLS}}
\def\nels{\mathrm{nes\ell s}}
\def\nols{\mathrm{nos\ell s}}

\def\rdn{\mathbf{rdn}}
\def\cdn{\mathbf{cdn}}
\def\dn{\mathbf{dn}}
\def\eqn{\mathbf{eqn}}
\def\inv{\mathbf{inv}}
\def\pos{\mathtt{pos}}
\def\match{\mathtt{match}}
\def\llrr#1{\llbracket #1\rrbracket}
\def\Orb{\mathrm{Orb}}
\def\cross{\mathbf{cross}}
\def\cost{\mathbf{cost}}

\def\CT{\mathrm{C.T.}}
\def\Itype#1{\mathtt{type}_{#1}}
\def\emlat{emi-Latin }
\def\semlat{s\emlat }
\def\Semlat{S\emlat }

\def\libs{\textbackslash libs}

\title{ Hyperpfaffians of fundamental antisymmetric tensors and the Alon--Tarsi conjecture}
\author{%
  Ammar Aboud\thanks{USTHB, Faculty of Mathematics, RECITS Laboratory,
  Algiers, Algeria. \texttt{aboudam@gmail.com}}
  \and
  Hac\`ene Belbachir\thanks{USTHB, Faculty of Mathematics, RECITS Laboratory,
  Algiers, Algeria; GR2IF, Universit\'e de Rouen Normandie, Avenue de
  l'Universit\'e, 76801 Saint-\'Etienne-du-Rouvray, France.
  \texttt{hacenebelbachir@gmail.com}, \texttt{hbelbachir@usthb.dz}}
  \and
  Jean-Gabriel Luque\thanks{\libs, Universit\'e de Rouen Normandie,
  Avenue de l'Universit\'e, 76801 Saint-\'Etienne-du-Rouvray, France.
  \texttt{jean-gabriel.luque@univ-rouen.fr}}%
}
\date{\today}

\begin{document}
\maketitle

\begin{abstract}
We study a one-parameter family $\mathtt {PF}^{(m)}$ of hyperpfaffians of tensors of order $mk$, defined by an alternating sum over $k$-tuples of permutations with increasing blocks of size $m$.
It interpolates between the Cayley hyperdeterminant ($m=1$) and the hyperpfaffian of Barvinok  ($k=1$), and contains the Pfaffian as a special case.
Using the Grassmann--Berezin calculus, we prove a hyperminor formula and a Laplace-type expansion for $\mathtt{PF}^m$.
Evaluated on the fundamental antisymmetric tensor, $\mathtt{PF}^m$ counts, with signs, the semi-Latin squares of type $(m,k)$.
This generalizes a theorem of Gherardelli and places the Alon--Tarsi conjecture inside a family of conjectures indexed by $m$. We study the combinatorics of the hyperpfaffian minors in order to investigate this generalized version of the Alon--Tarsi conjecture.
\medskip


\end{abstract}

\section{Introduction}
The determinant, whose origins go back to Seki and Leibniz in the 17th century, has two classical extensions.
The first one was introduced by Pfaff \cite{Pfaff1815} in 1815 and concerns skew-symmetric matrices. This quantity was studied by Cayley, who  gave it its name \cite{Cay3}. One of its remarkable properties is that, when applied to a skew-symmetric matrix, its square is equal to the determinant of the matrix.
The second one concerns arrays with more than two indices: Cayley defined in 1843 the hyperdeterminant of a tensor of even order \cite{Cay1,Cay2}, a sum over tuples of permutations weighted by the product of their signatures, which was later taken up by Gegenbauer \cite{Geg}. Lecat's treatise \cite{Lecat1910} and his history of determinants in several dimensions \cite{Lecat1911} give an account of this theory up to 1910.
The two directions were merged by Barvinok \cite{Barv}, who introduced the hyperpfaffian of a tensor of order $m$ in the context of matroid intersection and matroid parity problems: the sum now runs over permutations whose images are increasing on consecutive blocks of $m$ indices, so that the Pfaffian is the case $m=2$.
One of the authors and Jean-Yves Thibon used this version of the hyperdeterminant and of the hyperpfaffian in  \cite{LT}. Hyperpfaffians were further studied by Redelmeier \cite{Redelmeier} and Abdesselam \cite{Abd} using the Grassmann--Berezin calculus. 

The definition used in the present paper is a generalization of the Barvinok hyperpfaffian, which depends on a block size $m$ and a number $k$ of tensor slots. It comes from a short unpublished note by two of the authors \cite{AboudLuque2016} and was rediscovered independently by Ishikawa and Zeng \cite{IshikawaZeng2020}, who show that it reduces to Barvinok's hyperpfaffian. It defines a family $\Pf m$, indexed by the block size $m$ for a tensor of order $mk$, which interpolates between the Cayley hyperdeterminant for $m=1$ and the hyperpfaffian of Barvinok for $k=1$ (the Pfaffian is the case $(m,k)=(2,1)$).
It is realised as a Berezin integral over $k$ families of Grassmann variables, and this realisation is the engine of the proofs, in particular of a Laplace expansion for the minors of $\Pf m$.

The motivation of this generalization comes both from combinatorics and algebra but in this paper we investigate only the combinatorial counterpart.
Alon and Tarsi \cite{AT} conjectured that the numbers of even and odd Latin squares of even order differ and this statement was reformulated by Gherardelli \cite{Ghe} and Zappa \cite{Zappa} as the non-vanishing of the Cayley hyperdeterminant of a fundamental antisymmetric tensor.
The family $\Pf m$ extends this picture from Latin squares to \semlat squares.

The paper is organized as follows.
In Section~\ref{sec_combidef} we define $\Pf m$ by an alternating sum over $k$-tuples of permutations with increasing blocks, and in Section~\ref{sec:GB} we give its Grassmann--Berezin realization, from which we derive a hyperminor formula and a Laplace-type expansion.
Section~\ref{sec:LQ} introduces \semlat squares and studies their combinatorics. In particular, we give a generalization of the Alon--Tarsi  conjecture.
In Section~\ref{sec_hyperpfaffLatin} we show that  hyperpfaffians of fundamental antisymmetric tensors $\mathcal A^{mk}$, with $mk$ indices, count \semlat squares with signs. This generalizes the theorem of Gherardelli \cite{Ghe}. We then study the hyperpfaffian minors of $\mathcal A^{mk}$  and we prove the strict positivity of $\Pf m\mathcal A^{mk}$ in the case $k=4$ (Theorem~\ref{theo_conjmeq4}).
Section~\ref{sec_combi} is devoted to the combinatorics of these minors. The results of this section allow us to describe in Section~\ref{sec_algo} an algorithm for computing $\Pf m\mathcal A^{mk}$ which is based on the Laplace expansion.

\section{Hyperpfaffians}

This section introduces the interpolating polynomial $\Pf m$ in two
equivalent ways: by a combinatorial alternating sum, and by a
Grassmann--Berezin integral
\subsection{Combinatorial definition\label{sec_combidef}}
Let $M=\left(M_{i_1,\dots,i_{mk}}\right)_{1\leq i_1,\dots,i_{mk}\leq mn}$ be a
tensor. The hyperpfaffian  of order $m$ is a generalization of the pfaffian of a matrix defined by
\begin{equation}\label{defpfaffian}
 \Pf m(M):=\frac1{n!}\sum \epsilon(\sigma_1)\cdots\epsilon(\sigma_k)
 \prod_{i=1}^nM_{\sigma_1((i-1)m+1),\dots,\sigma_1(im),\dots,
 \sigma_k((i-1)m+1),\dots,\sigma_k(im)},
\end{equation}
where the sum runs over the $k$-tuples of permutations
$(\sigma_1,\dots,\sigma_k)\in \S_{mn}^k$ satisfying
$\sigma_{j}((i-1)m+1)<\cdots<\sigma_j(im)$ for all $1\leq j\leq k$ and
$1\leq i\leq n$.

 For $m=1$ we recover the Cayley hyperdeterminant \cite{Cay2},
\begin{equation}
 \Pf1(M)=\Det(M)= \frac1{n!}
 \sum_{\sigma_1,\dots,\sigma_k\in\S_{n}}
 \epsilon(\sigma_1)\cdots\epsilon(\sigma_k)\prod_{i=1}^nM_{\sigma_1(i),\dots,\sigma_k(i)}.
\end{equation}
For $m=2$ and $k=1$, we recover the definition of the Pfaffian \cite{Cay3},
\begin{equation}
 \Pf2(M)=\mathrm{Pf}(M)= \frac1{n!}
 \sum
 \epsilon(\sigma)\prod_{i=1}^nM_{\sigma(2i-1),\sigma(2i)},
\end{equation}
where the sum is over the permutations $\sigma \in\S_{2n}$ such that $\sigma(2i-1)<\sigma(2i)$ for each $1\leq i\leq n$. \\
For $k=1$, we recover the definition of the hyperpfaffian as in \cite{Barv,LT},
\begin{equation}
 \Pf m(M):=\frac1{n!}\sum \epsilon(\sigma)
 \prod_{i=1}^nM_{\sigma((i-1)m+1),\dots,\sigma(im)},
\end{equation}
where the sum runs over the permutations
$\sigma\in \S_{mn}$ satisfying
$\sigma((i-1)m+1)<\cdots<\sigma(im)$  for all 
$1\leq i\leq n$.

\begin{remark}\label{rem:ends}
If $n\neq 1$ and $mk$ is odd then $\Pf m(M)=0$. Indeed, in the right hand sum of \eqref{defpfaffian}, each term $\displaystyle \mu=\prod_{i=1}^nM_{\sigma_1((i-1)m+1),\dots,\sigma_1(im),\dots,
 \sigma_k((i-1)m+1),\dots,\sigma_k(im)}$ appears $n!$ times.
 These occurrences correspond to an action of the symmetric group $\S_n$ on the $k$-tuple $(\sigma_1,\dots,\sigma_k)$ defined by $\tau\cdot(\sigma_1,\dots,\sigma_k)=(\sigma'_1,\dots,\sigma'_k)$ where $\sigma'_j((i-1)m+\iota)=\sigma_j((\tau(i)-1)m+\iota)$ for every $1\leq j\leq k$, $1\leq i\leq n$ and $1\leq\iota\leq m$. The signature of each permutation $\sigma'_j$ differs from that of $\sigma_j$ by a factor of $\varepsilon(\tau)^m$. Hence, in the expansion of \eqref{defpfaffian}, the term $\mu$ has the coefficient 
 \begin{equation}\frac1{n!}\sum_{\tau\in\S_n}\varepsilon(\tau)^{mk}=\left\{\begin{array}{ll}\frac{n!}{n!}=1&\mbox{if }mk\mbox{ is even},\\  0&\mbox{if } mk\mbox{ is odd.}\end{array}\right.\end{equation} 
\end{remark}

\subsection{Grassmann--Berezin calculus}\label{sec:GB}
Consider a set $\eta=\{\eta_1,\dots,\eta_N\}$ of anticommutative variables. If $I=\{i_1<\dots<i_n\}\subset \{1,\dots,N\}$, we denote $\eta_I=\eta_{i_1}\dots\eta_{i_n}$. If $I\uplus J$ is a partition of $\{1,\dots,N\}$, rearranging the factors of $\eta_I\eta_J$ makes a sign appear :
\begin{equation}
\eta_I\eta_J=\pm\eta_{\{1,\dots,N\}}.
\end{equation}
The sign is precisely $(-1)^{\#\{i>j:i\in I, j\in J\}}$.
\begin{example}
    Consider the monomial $\eta_{\{1,3,6\}}\eta_{\{2,4,5,7\}}$. The sign is the sign of the permutation of $\S_7$ allowing us to sort the sequence $(1,3,6,2,4,5,7)$ in the increasing order. We have
    \begin{equation}
        \begin{array}{rcl}
\eta_{\{1,3,6\}}\eta_{\{2,4,5,7\}}&=&-\eta_{\{1,3\}}\eta_{\color{blue} 2}\eta_{\color{blue}6}\eta_{\{4,5,7\}}\\
&=&\eta_{\{1,{\color{blue}2},{\color{blue}3}\}}\eta_6\eta_{\{4,5,7\}}\\
        &=&-\eta_{\{1,2,3,{\color{blue}4}\}}\eta_{\color{blue}6}\eta_{\{5,7\}}\\
        &=&\eta_{\{1,2,3,4,{\color{blue}5},{\color{blue}6},7\}}
        \end{array}
    \end{equation}
    The sign is obtained by counting the elements of the set $\{(6,2),(3,2),(6,4),(6,5)\}$.
\end{example}
For a given $i\in I$, we have $\#\{j<i:j\in J\}=(i-1)-\#\{i'<i:i'\in I\}$. Hence,
 $\#\{i>j:i\in I, j\in J\}=\sum_{i\in I}(i-1)-\binom{\#I}2=:\llrr I$. So we have
\begin{equation}\label{eq_simplereord}
\eta_I\eta_J=(-1)^{\llrr I}\eta_{1,\dots,N}.
\end{equation}
The aim is to use Grassmann variables to provide an alternative definition of the hyperpfaffian.\\
Let $M$ be as in section \ref{sec_combidef} with $mk$ even, and consider $k$ families of formal
variables $\eta^{(i)}=\{\eta^{(i)}_1,\dots,\eta^{(i)}_{mn}\}$ ($i=1,\dots,k$)
subject to
$\eta^{(i)}_{j_1}\eta^{(i)}_{j_2}=-\eta^{(i)}_{j_2}\eta^{(i)}_{j_1}$ within
each family and
$\eta^{(i_1)}_{j_1}\eta^{(i_2)}_{j_2}=\eta^{(i_2)}_{j_2}\eta^{(i_1)}_{j_1}$
across distinct families. The Berezin integral \cite{Berez} (see also \cite{Abd}) of a polynomial
$f$ in these variables is
$\int d\eta_{j_1}^{(i_1)}\cdots d\eta_{j_r}^{(i_r)}f
:={\partial\over\partial\eta_{j_1}^{(i_1)}}\cdots
{\partial\over\partial\eta_{j_r}^{(i_r)}}f$,
each derivative acting as a left derivation. For
$J=\{j_1<\cdots<j_\ell\}$ we write
$\eta^{(i)}_J=\eta^{(i)}_{j_1}\cdots\eta^{(i)}_{j_\ell}$ and  $d\eta^{(i)}_J=d\eta_{j_\ell}d\eta_{j_{\ell-1}}\cdots d\eta_1$. Note that the order is reversed so that $\int d\eta_J\eta_J=1$.
For any $k$-tuple $I=(I^{(1)},\dots,I^{(k)})$ we define $\int_I=\int d\eta^{(1)}_{I^{(1)}}\cdots d\eta^{(k)}_{I^{(k)}}$.

Let us set
\begin{equation}\label{eq:Omega}
\Omega_{m}(M):=\sum M_{i_1\dots i_{mk}}\,
\eta^{(1)}_{\{i_1,\dots,i_m\}}\cdots
\eta^{(k)}_{\{i_{(k-1)m+1},\dots,i_{km}\}},
\end{equation}
the sum being over the $k$-tuples of increasing subsets of size $m$
\begin{equation}(\{i_1<\cdots<i_m\},\{i_{m+1}<\cdots<i_{2m}\},\dots,\{i_{(k-1)m+1}<\cdots<i_{km}\}).\end{equation} Reorganizing
monomials in $\Omega_m(M)^n$ yields
\begin{equation}\label{eq_hypfafalt}
    \Pf m(M)=\frac1{n!}\int_{(\{1,\dots,mn\},\dots,\{1,\dots,mn\})}\Omega_m(M)^n.
\end{equation}
Indeed, 
\begin{equation}\label{eq_Omegan}
\Omega_m(M)^n=\sum_{J^1,\dots,J^n}\left(\prod_{a=1}^nM_{J^a}\right)\omega_{J^1}\cdots \omega_{J^n}
\end{equation}
where the sum is over the $k$-tuples $J^a=(J_1^a,\dots,J_k^a)$ with $J^a_i\subset\{1,\dots,mn\}$ and $\#J^a_i=m$, and with the notation $\omega_{J}=\eta^{(1)}_{J_1}\cdots\eta^{(k)}_{J_k}$ and $M_J=M_{j_1,\dots,j_{mk}}$ if $J=(\{j_1<\cdots<j_m\},\{j_{m+1}<\dots<j_{2m}\},\dots,\{j_{(k-1)m+1}<\cdots<j_{km}\}).$\\ 
Since the families commute with one another, they can be grouped into factors as
\begin{equation}\label{eq_omegafact}
\omega_{J^1}\cdots\omega_{J^n}=\prod_{i=1}^k\eta_{J^1_i}^{(i)}\cdots\eta_{J^n_i}^{(i)}.
\end{equation}
Each factor is a product of $mn$ anticommutative variables; so it is non vanishing if and only if for each i, $J_i^1\uplus\cdots\uplus J_i^n$ defines a partition of $\{1,\dots,mn\}$ in $n$ blocks of size $m$. But the set of the $n$-tuples $(J^1,\dots,J^n)$ forming a partition of $\{1,\dots,mn\}$ into $n$ blocks of size $m$ is in bijection with the set of permutations $\sigma\in\S_{mn}$ satisfying $\sigma((i-1)m+1)<\cdots<\sigma(im)$ for all $1\leq i\leq n$. An explicit bijection is obtained by reading the word $j_1^1\cdots j_m^1j_1^2\cdots j_m^2\cdots j_1^n\cdots j_m^n$, where $J^i=\{j^i_1<\cdots<j^{i}_m\}$, as the word of the images of a permutation $\sigma$. This bijection allows us to associate to each factor $\eta_{J^1_i}^{(i)}\cdots\eta_{J^n_i}^{(i)}$ in \eqref{eq_omegafact} a permutation $\sigma_i\in\S_{mn}$ such that 
\begin{equation}
    \eta_{J^1_i}^{(i)}\cdots\eta_{J^n_i}^{(i)}=\eta^{(i)}_{\sigma_i(1)}\cdots \eta^{(i)}_{\sigma_i(mn)}=\varepsilon(\sigma_i)\eta^{(i)}_{\{1,\dots,mn\}}.
\end{equation}
With this notation a product $\prod_{a=1}^nM_{J^a}$ in \eqref{eq_Omegan} that has a non-zero contribution becomes \begin{equation}\prod_{a=1}^nM_{J^a}=\prod_{a=1}^{n}M_{\sigma_1((a-1)m+1),\dots,\sigma_1(am),\dots,\sigma_k((a-1)m+1),\dots,\sigma_k(am)}\end{equation} for some $(\sigma_{1},\dots,\sigma_k)\in\S_{mn}^k$. Hence, by Definition \eqref{defpfaffian}, we obtain
\begin{equation}\label{eq_altpfaf}
\Omega_m(M)^n=n!\Pf m(M)\omega_{(\{1,\dots,mn\},\cdots,\{1,\dots,mn\})}.
\end{equation}
More generally, we have
\begin{proposition}\label{prop-Minors}
Let {$1\le\ell\le n$} and let $I=(I^{(1)},\dots, I^{(k)})$ be a $k$-tuple of subsets of
$\{1,\dots,mn\}$ of cardinality $\ell m$. Then
\begin{equation}
\frac1{\ell!}\int_I
\Omega_m(M)^\ell=
\Pf m\left(M\left[\overbrace{I^{(1)}|\dots|I^{(1)}}^{\times m}|\cdots|
\overbrace{I^{(k)}|\dots|I^{(k)}}^{\times m}\right]\right),
\end{equation}
where $M[I_1|\cdots|I_{mk}]$ is the tensor  obtained by restricting
the $s$-th index to $I_s$ in $M$. 
\end{proposition}
\begin{proof}
We have 
\begin{equation}
\Omega_m(M)^\ell=\sum_{J^1,\dots,J^\ell}\left(\prod_{a=1}^\ell M_{J^a}\right)\omega_{J^1}\cdots \omega_{J^\ell}+\Gamma,
\end{equation}
where the sum is over the $k$-tuples $J^a=(J_1^a,\dots,J_k^a)$ with $J^a_i\subset I^{(i)}$ and $\#J^a_i=m$ and $\int_I\Gamma=0$. Setting $M'=M\left[\overbrace{I^{(1)}|\dots|I^{(1)}}^{\times m}|\cdots|
\overbrace{I^{(k)}|\dots|I^{(k)}}^{\times m}\right]$, we have 
\begin{equation}M'_{j_1,\dots,j_{mk}}=M_{i^1_{j_1},\dots,i^1_{j_m},i^2_{j_{m+1}},\dots,i^2_{j_{2m}},\dots,
i^k_{j_{(k-1)m+1}},\dots,i^k_{j_{km}}},
\end{equation}
where $I^{(a)}=\{i^{a}_1<\dots<i^a_{\ell m}\}$ for each $1\leq a\leq k$. Using the change of variables $\eta^{(a)}_{i^a_j}\rightarrow \eta^{(a)}_{j}$, we find
\begin{equation}
\begin{array}{rcl}
\displaystyle\int_I\Omega_m(M)^\ell&=&\displaystyle\int_I {\sum_{J^1,\dots,J^\ell}}'\left(\prod_{a=1}^\ell M_{J^a}\right)\omega_{J^1}\cdots \omega_{J^\ell}\\
&=&\displaystyle\int_{(\{1,\dots,\ell m\},\dots,\{1,\dots,\ell m\})}{\sum_{J^1,\dots,J^\ell}}''\left(\prod_{a=1}^\ell M'_{J^a}\right)\omega_{J^1}\cdots \omega_{J^\ell}\\
&=&\displaystyle\int_{(\{1,\dots,\ell m\},\dots,\{1,\dots,\ell m\})}\Omega_m(M')^\ell,
\end{array}
\end{equation}
where the symbol $\sum'$ means that the sum is over the $k$-tuples $J^a=(J_1^a,\dots,J_k^a)$ with $J^a_i\subset I^{(i)}$ and $\#J^a_i=m$ and the symbol $\sum''$ means that the sum is over the $k$-tuples $J^a=(J_1^a,\dots,J_k^a)$ with $J^a_i\subset \{1,\dots,\ell m\}$ and $\#J^a_i=m$.\\
Hence, the proof follows from \eqref{eq_hypfafalt}.
\end{proof}
Throughout the remainder of the paper, to simplify the notation, we will write $M[I]=M\left[\overbrace{I^{(1)}|\dots|I^{(1)}}^{\times m}|\cdots|
\overbrace{I^{(k)}|\dots|I^{(k)}}^{\times m}\right]$ for any $k$-tuple $I=(I^{(1)},\dots,I^{(k)})$.



\subsection{A Laplace-type expansion}
Using the formalism of Grassmann variables, we can derive Laplace-type expansion formulas and interpret them as consequences of a Cauchy-type formula :
\begin{equation}\label{eq_Cauchy}
\left(\sum_Ia_I\eta_I\right)\left(\sum_Ib_I\eta_I\right)=
\sum_I\left(\sum_{I_1\uplus I_2=J}(-1)^{\#\{i>j:i\in I_1, j\in I_2\}}a_{I_1}b_{I_2}\right)\eta_I.
\end{equation}

In particular, from \eqref{eq_simplereord}, we obtain
\begin{equation}\label{eq_Cauchycoeff}
\int_{\{1,\dots,N\}}\left(\sum_Ia_I\eta_I\right)\left(\sum_Ib_I\eta_I\right)=
\sum_{I\uplus J=\{1,\dots,N\}}(-1)^{\llrr I}a_Ib_J.
\end{equation}

The Laplace expansion for a hyperpfaffian comes from the factorization
\begin{equation}\label{eq_omegaomega}
    \Omega_m(M)^n=\Omega_m(M)^{n'}\,\Omega_m(M)^{n-n'}
    \end{equation}in the Grassmann algebra. Hence applying \eqref{eq_Cauchycoeff} for each family of variables, we find the following result

\begin{theorem}\label{Laplace}
Let $1\le n'<n$. Then
\[
\binom{n}{n'}\Pf m(M)=\sum (-1)^{\llbracket I\rrbracket}\,
\Pf m\left(M[I]\right)\Pf m\left(M[J]\right),
\]
where the sum runs over all the pairs of  $k$-tuples $(I,J)$ where $(I^{(1)},\dots,I^{(k)})$ is a
$k$-tuple of subsets of $\{1,\dots,nm\}$ of cardinality $n'm$,
and $J=(J^{(1)},\dots,J^{(k)})$ with $J^{(i)}=\{1,\dots,nm\}\setminus I^{(i)}$ for $1\le i\le k$, and
$\llbracket I\rrbracket=\sum_{i=1}^k\llrr{I^{(i)}}\equiv k\binom{n'm+1}2+\sum_{i=1}^k\sum_{e\in I^{(i)}}e\pmod2$.
\end{theorem}


As a special case where $n'=1$, we obtain the formula of expansion of a hyperpfaffian along the first block.
\begin{corollary}\label{cor:firstblock}
Let $mk$ be even. One has
\[
\Pf m(M)=\sum (-1)^{\llbracket I\rrbracket}\,M_I\,
\Pf m\left(M[J]\right),
\]
where the sum runs over the $k$-tuples $(I^{(1)},\dots,I^{(k)})$ of
subsets of $\{1,\dots,nm\}$ of cardinality $m$ with $1\in I^{(1)}$, and
$\llbracket I\rrbracket$ is taken with $n'=1$.
\end{corollary}

\begin{proof}
Write $\Omega_m(M)=\Omega'+\Omega''$, where $\Omega'$ collects the terms
containing $\eta^{(1)}_1$. Then $\Omega'^2=0$, because
$\big(\eta^{(1)}_1\big)^2=0$. The integral of $\Omega''^{\,n}$ vanishes,
because $\eta^{(1)}_1$ does not occur in it. Since $\Omega'$ and $\Omega''$
are even, they commute, and the integral of $\Omega_m(M)^n$ equals the
integral of $n\,\Omega'\,\Omega''^{\,n-1}$. Proposition~\ref{prop-Minors} applied
to $\Omega''^{\,n-1}$ and the sign computation of Theorem~\ref{Laplace}
conclude.
\end{proof}

For another tensor $N$ of the same shape as $M$, linearity gives
$\Omega_m(M+N)=\Omega_m(M)+\Omega_m(N)$. Assuming $mk$ even, the  polynomials $\Omega_m(M)$ and $\Omega_m(N)$ commute each with the other and then 
$\Omega_m(M+N)^n=\sum_{\ell}\binom n\ell
\Omega_m(M)^\ell\Omega_m(N)^{n-\ell}$. Using again the Cauchy formula \eqref{eq_Cauchycoeff}, we obtain:

\begin{corollary}\label{cor:sum}
When $mk$ is even, we have,
$\displaystyle
\Pf m(M+N)=\sum_{\ell=0}^n\sum (-1)^{\llbracket I\rrbracket}
\Pf m(M[I])\,\Pf m(N[J])$,
the inner sum running over the pairs $(I,J)$ with
$\mathrm{card}(I^{(s)})=\ell m$ and $J^{(s)}=\{1,\dots,nm\}\setminus I^{(s)}$.
\end{corollary}
For $\ell = 0$ and $\ell = n$, the hyperpfaffian of the empty tensor is $1$.

\section{\Semlat squares\label{sec:LQ}}
\subsection{Definitions and examples}
An $(m,k)$-\emph{\semlat square} \cite{Bailey1988,PreeceFreeman1983} is a $k\times k$-array $c$ whose entries are subsets of $\{1,\dots,mk\}$,
 each of cardinality $m$, such that the entries in every row and every column form a partition of $\{1,\dots,mk\}$.
We denote by $\LS(m,k)$ the set of all $(m,k)$-\semlat squares.
For each cell $(i,j)$ of $c\in \LS(m,k)$, we associate the increasing word formed by its elements, denoted by $w_c[i,j]$.
For each row $i$, the concatenation
$
w_c[i,1]\cdot w_c[i,2]\cdots w_c[i,k]
$
defines a permutation $\sigma_c^{i,-}\in\mathfrak S_{mk}$. Similarly, for each column $j$, the concatenation
$
w_c[1,j]\cdot w_c[2,j]\cdots w_c[k,j]
$
defines a permutation $\sigma_c^{-,j}\in\mathfrak S_{mk}$.

We define $\varepsilon(c)$ as the product of the signs of all these permutations:
\begin{equation}
\varepsilon(c)=
\prod_{i=1}^k\operatorname{sgn}(\sigma_c^{i,-})
\prod_{j=1}^k\operatorname{sgn}(\sigma_c^{-,j}).
\end{equation}
A \semlat square $c$ is said to be  \emph{even} (resp. \emph{odd}) if $\varepsilon(c)=1$ (resp. $\varepsilon(c)=-1$). 
\begin{example}\label{ex_quasilatin}
    The array $$c=\begin{array}{|c|c|c|}\hline
\{1,2\}&\{3,4\}&\{5,6\}\\\hline
\{3,5\}&\{1,6\}&\{2,4\}\\\hline
\{4,6\}&\{2,5\}&\{1,3\}\\\hline\end{array}$$
is an example of $(2,3)$-\semlat square.
The lines give the $3$ permutations $\sigma_c^{1,-}=123456$, $\sigma_c^{2,-}=351624$,  and
$\sigma_c^{3,-}=462513$. The columns give $3$ permutations $\sigma_c^{-,1}=123546$, $\sigma_c^{-,2}=341625$, and $\sigma_c^{-,3}=562413$.
Hence, $\varepsilon(c)=\varepsilon(\sigma_c^{1,-})\varepsilon(\sigma_c^{2,-})\varepsilon(\sigma_c^{3,-})\varepsilon(\sigma_c^{-,1})\varepsilon(\sigma_c^{-,2})\varepsilon(\sigma_c^{-,3})=-1$.
\end{example}
For $k=1$ there is a unique $(m,1)$-\semlat square which is the array $\begin{array}{|c|}\hline\{1,\dots,m\}\\\hline\end{array}.$\ We assume now that $k>1$.\\
The set of even (resp. odd) \semlat squares is denoted by $\ELS(m,k)$ (resp. $\OLS(m,k)$) and its cardinality by $\els(m,k)$ (resp. $\ols(m,k)$). Straightforwardly, we have
\begin{equation}
    \sum_{c\in\LS(m,k)}\varepsilon(c)=\els(m,k)-\ols(m,k).
\end{equation}
We define the action of a permutation $\tau$ on a \semlat square $c$ by setting $(\tau\cdot c)_{i,j}=c_{i,\tau^{-1}(j)}$.  The blocks of size $m$ in each row are simply permuted. A transposition of two blocks of size $m$ induces $m^2$ transpositions of individual elements. So we have, $\varepsilon(\sigma^{i,-}_{\tau\cdot c})=\varepsilon(\tau)^{m^2}\varepsilon(\sigma^{i,-}_{c})$. By contrast, the words associated with the columns are merely permuted among themselves, so the product of their signs remains unchanged. So we deduce 
\begin{equation}
\varepsilon(\tau\cdot c)=\varepsilon(\tau)^{m^2k}\varepsilon(c).
\end{equation}
As a consequence, if $mk$ is odd we obtain $ \sum_{c\in\LS(m,k)}\varepsilon(c)=0$.\\
From now on, we assume $mk$ even. In that case, for any permutation $\tau$, we have
\begin{equation}\label{eq_taueven}
\varepsilon(\tau\cdot c)=\varepsilon(c).
\end{equation}
We say that a \semlat square is \emph{normalized}, if for every pair $1\leq i<j\leq k$, $\min c_{1,i}<\min c_{1,j}$. We denote by $\NLS(m,k)$ (resp. $\NELS(m,k)$, $\NOLS(m,k)$), the set of normalized (resp. normalized even, normalized odd) $(m,k)$-\semlat squares. We denote also by $\nels(m,k)$ (resp. $\nols(m,k)$) the number of elements of $\NELS(m,k)$ (resp. $\NOLS(m,k)$). There is a unique normalized \semlat square in the orbit of a given \semlat square ({\it i.e.} for any \semlat square $c$ there exists a unique normalized \semlat square $c'$ such that $c'=\tau\cdot c$ for some $\tau\in\S_k$).
\begin{example}
    The set 
    $$ \begin{array}{l}
\left\{\begin{array}{|c|c|c|}\hline
\{1,2\}&\{3,4\}&\{5,6\}\\\hline
\{3,5\}&\{1,6\}&\{2,4\}\\\hline
\{4,6\}&\{2,5\}&\{1,3\}\\\hline\end{array},  
\begin{array}{|c|c|c|}\hline
\{3,4\}&\{1,2\}&\{5,6\}\\\hline
\{1,6\}&\{3,5\}&\{2,4\}\\\hline
\{2,5\}&\{4,6\}&\{1,3\}\\\hline\end{array},  
\begin{array}{|c|c|c|}\hline
\{1,2\}&\{5,6\}&\{3,4\}\\\hline
\{3,5\}&\{2,4\}&\{1,6\}\\\hline
\{4,6\}&\{1,3\}&\{2,5\}\\\hline\end{array},\right.
\\\\
\left.
\begin{array}{|c|c|c|}\hline
\{5,6\}&\{3,4\}&\{1,2\}\\\hline
\{2,4\}&\{1,6\}&\{3,5\}\\\hline
\{1,3\}&\{2,5\}&\{4,6\}\\\hline\end{array}, 
\begin{array}{|c|c|c|}\hline
\{3,4\}&\{5,6\}&\{1,2\}\\\hline
\{1,6\}&\{2,4\}&\{3,5\}\\\hline
\{2,5\}&\{1,3\}&\{4,6\}\\\hline\end{array},
\begin{array}{|c|c|c|}\hline
\{5,6\}&\{1,2\}&\{3,4\}\\\hline
\{2,4\}&\{3,5\}&\{1,6\}\\\hline
\{1,3\}&\{4,6\}&\{2,5\}\\\hline\end{array}
\right\}
\end{array}$$
defines an orbit for the permutation of the columns. In this orbit, only the \semlat square $c$ defined in Example \ref{ex_quasilatin} is normalized. Notice also that all the \semlat squares of this orbit are odd.
\end{example}
From \eqref{eq_taueven}, the action of $\tau$ does not change the sign of a \semlat square, and we obtain
\begin{equation}\label{eq_el2nel}
\els(m,k)-\ols(m,k)=\sum_{c\in\LS(m,k)}\varepsilon(c)=k!\sum_{c\in\NLS(m,k)}\varepsilon(c)=k!(\nels(m,k)-\nols(m,k)).
\end{equation}
\begin{remark}
If we interchange the last two rows of a normalized \semlat square, we obtain another normalized \semlat square whose sign has been multiplied by $(-1)^{mk}$. Hence, when $mk$ is odd, the difference between the number of even and odd normalized \semlat squares is zero. Consequently, identity \eqref{eq_el2nel} holds regardless of the parity of $mk$.
\end{remark}
\subsection{A generalized Alon--Tarsi conjecture}
\begin{table}[h]
\[\small
\begin{array}{|c|ccccc|}
\hline m\setminus k& 1&2             &3                      &4                                  &5    \\\hline
1& 1&1&0&4&0 \\
                
2& 1&3             &{-45}                  &34020                              & 137781000 \\
                  
3&1&10             &0                      &593824000           &0                                     \\
                 
4&1&35             &259875                 &14595143062500         &329923463839297453125000\\
                  
5&1&126&0                      & 438539456929077504               &0                                    \\
                 
6&1&462            &-2401439040&15040813631977429680384&     4916624320849990847258707303098101760000                                                                    \\\hline
\end{array}
\]

\[
\begin{array}{|c|ccc|}
\hline m\setminus k& 6                               &7    &8  \\\hline
1& 2304&0    &6210846720 \\
                
2&875381112144000& 124211047037953075200000 &?\\
                  
3&  2188168674034416353280000000                          &0    &?\\
                 
4&14934861720197372652460343613281250000000                               &?&?\\
                \hline
\end{array}
\]
\caption{First values of $\frac1{(k-1)!}(\nels(m,k)-\nols(m,k))$.\label{tab_pfa}}
\end{table}
For $m=1$, $\els(1,k)-\ols(1,k)$ is the Alon--Tarsi number of the Latin
squares of order $k$. The Alon--Tarsi conjecture \cite{AT} states that it is
non-zero when $k$ is even. It is known for $k=p+1$ \cite{Dr1} and for $k=p-1$
\cite{Glynn}, where $p$ is an odd prime\, and for $k\leq8$ \cite{StonesWanless2012}. We propose the following extension.

\begin{conjecture}\label{conj_GAT}
Let $k$ be even and $m\geq1$. Then $\els(m,k)-\ols(m,k)>0$.
\end{conjecture}

The conjecture holds for $k=2$ (Section~\ref{sec_kleq3}) and for $k=4$
(Theorem~\ref{theo_conjmeq4}). For $k$ odd and $mk$ even, the sign varies. For
instance, it is $(-1)^{m/2}$ for $k=3$ (Section~\ref{sec_kleq3}).

Note that, when $mk$ is even, Table \ref{tab_pfa} counts a particular subset of \semlat squares.
A \semlat square $c\in\LS(m,k)$ is called \emph{diagonal} if
$1\in c_{i,i}$ for every $1\le i\le k$, that is, if $\pi^{c,1}=\mathrm{id}$.
We denote by $\LS^{\mathrm{diag}}(m,k)$ the set of diagonal $(m,k)$-\semlat
squares, and by $\NLS^{\mathrm{diag}}(m,k)=\NLS(m,k)\cap\LS^{\mathrm{diag}}(m,k)$
the set of \emph{normalized diagonal} \semlat squares, i.e.\ those satisfying
$\min c_{1,1}<\min c_{1,2}<\dots<\min c_{1,k}$.
Let $\NELS^{\mathrm{diag}}(m,k)$ (resp.\ $\NOLS^{\mathrm{diag}}(m,k)$) be the
subset of even (resp.\ odd) ones, and
\[
\nels^{\mathrm{diag}}(m,k)=\#\NELS^{\mathrm{diag}}(m,k),\qquad
\nols^{\mathrm{diag}}(m,k)=\#\NOLS^{\mathrm{diag}}(m,k).
\]
For $m=1$, a diagonal normalized \semlat square is a Latin square whose first
row is $1,2,\dots,k$ and whose main diagonal is constant, equal to $1$; these are the
normalized unipotent Latin squares considered by Zappa.
Note that the group $\S_k$ acting on columns does not preserve the diagonal
condition, and that when $mk$ is odd the difference
$\nels(m,k)-\nols(m,k)$ vanishes, whereas
$\nels^{\mathrm{diag}}(m,k)-\nols^{\mathrm{diag}}(m,k)$ need not.
This definition suggests a possible generalization of Zappa's conjecture  \cite{Zappa}.

\begin{conjecture}\label{conj_zappa}
	For all integers $m,k\ge1$,
	\[
	\nels^{\mathrm{diag}}(m,k)-\nols^{\mathrm{diag}}(m,k)\neq0 .
	\]
\end{conjecture}

For $m=1$ this is Zappa's conjecture \cite{Zappa}.
\begin{remark}
The first values of
	$\nels^{\mathrm{diag}}(m,k)-\nols^{\mathrm{diag}}(m,k)$ for $mk$ odd are
	\[
	\begin{array}{|c|ccc|}
		\hline m\setminus k&3&5&7\\\hline
		1&-1&-24&368\,640\\
		3&2\,240&-1\,551\,988\,838\,400\,000&?\\
		5&-15\,891\,876&-7\,444\,998\,247\,443\,844\,603\,275\,761\,025\,024	&?\\
		7&15\,629\,184\,000&?&?\\\hline
	\end{array}
	\]
	and none of them vanishes.
	These values are obtained from the constant-term formula \eqref{eq_CTZappa} given in Section \ref{sec_conclusion}, whose proof follows the approach of  Theorem \ref{thm_AT2CT}. The purpose of the present discussion is merely to illustrate that many properties and conjectures concerning Latin squares seem to admit natural generalizations to \semlat squares.
\end{remark}
\subsection{Transport classes of \semlat squares}

For any $c\in\LS(m,k)$ and $1\leq a\leq mk$, we consider the matrix $P(c,a)\in\{0,1\}^{k\times k}$, such that $P(c,a)_{i,j}=1$ if and only if $a\in c_{i,j}$. We observe that $P(c,a)$ is the matrix of a permutation $\pi^{c,a}$. We assimilate the matrix $P(c,a)$ to the permutation $\pi^{c,a}$. We define the map $\pi:\LS(m,k)\rightarrow \S_k^{mk}$ by $\pi(c)=(\pi^{c,1},\cdots,\pi^{c,mk})$. This map is obviously injective and its image is
\begin{equation}
\label{eq_impi}
\Im_\pi:=\left\{(\sigma^1,\dots,\sigma^{mk})\in \S_k^{mk}:\sum_{a=1}^{mk}\sigma^a=mU\right\}
\end{equation}
where $U$ is the $k\times k$-matrix all of whose each entries are equal to $1$.\\
For each pair of permutations $(\sigma,\sigma')$ we define the  \emph{row dominance number} (resp. \emph{column dominance number}) by $\rdn(\sigma,\sigma')=\#\{i:\sigma(i)<\sigma'(i)\}$ (resp. $\cdn(\sigma,\sigma')=\#\{i:\sigma^{-1}(i)<\sigma'^{-1}(i)\}$). The dominance number of a pair $(\sigma,\sigma')$ is $\dn(\sigma,\sigma')=\rdn(\sigma,\sigma')+\cdn(\sigma,\sigma')$ and we define also $\eqn(\sigma,\sigma')=\#\{i:\sigma(i)=\sigma'(i)\}=\#\{i:\sigma^{-1}(i)=\sigma'^{-1}(i)\}$.\\ 
Remark that for $1\leq a<b\leq mk$, the inequality $\pi^{c,b}(i)<\pi^{c,a}(i)$ (resp. $(\pi^{c,b})^{-1}(j)<(\pi^{c,a})^{-1}(j)$) is interpreted as an inversion on the word associated to the row $i$ (resp. the column $j$). Hence, we have
\begin{equation}\label{eq_sg2dom}
\varepsilon(c)=\prod_{1\leq a<b\leq mk}(-1)^{\dn(\pi^{c,b},\pi^{c,a})}.
\end{equation}
\begin{example}\label{ex_dn}
Consider again the \semlat square $$c=\begin{array}{|c|c|c|}\hline
\{1,2\}&\{{\color{blue}3},4\}&\{{\color{red}5},6\}\\\hline
\{{\color{blue}3},{\color{red}5}\}&\{1,6\}&\{2,4\}\\\hline
\{4,6\}&\{2,{\color{red}5}\}&\{1,{\color{blue}3}\}\\\hline\end{array}$$ as defined in Example \ref{ex_quasilatin}.
We have
$$
\pi^{c,\color{blue}3}=(1\ 2)\sim \begin{pmatrix}0&\color{blue} 1&0\\\color{blue}1&0&0\\0&0&\color{blue}1 \end{pmatrix}\mbox{ and }
\pi^{c,\color{red}5}=(1\ 3\ 2)\sim \begin{pmatrix}0&0&\color{red} 1\\\color{red}1&0&0\\0&\color{red}1&0 \end{pmatrix}.
$$
We have :\\ $\rdn((1\ 2),(1\ 3\ 2))=\#\{1\}=1$, $\cdn((1\ 2),(1\ 3\ 2))=\#\{2\}=1$, and $\eqn((1\ 2),(1\ 3\ 2))=\#\{2\}=\#\{1\}=1$.\\
We have also $\pi^{c,1}=\mathrm{id}$, $\pi^{c,2}=(2\ 3)$, $\pi^{c,4}=(1\ 2\ 3)$, and $\pi^{c,6}=(1\ 3)$. The values of $\dn(\pi^{c,a},\pi^{c,b})$ for $a<b$ are collected in the following array:
$$
\begin{array}{|c|cccccc|}
\hline &1&2&3&4&5&6\\\hline
1&-&2&2&3&3&2\\
2&-&-&4&2&2&2\\
3&-&-&-&2&2&4\\
4&-&-&-&-&3&2\\
5&-&-&-&-&-&2\\\hline
\end{array}
$$
Summing the entries of this array yields an odd number. So we recover that the \semlat square $c$ is odd.
\end{example}
We have also
\begin{equation}
\begin{array}{rcl}
\dn(\sigma,\sigma')+\dn(\sigma',\sigma)+2\eqn(\sigma,\sigma')&=&
\rdn(\sigma,\sigma')+\rdn(\sigma',\sigma)+\eqn(\sigma,\sigma')+\\&&
\cdn(\sigma,\sigma')+\cdn(\sigma',\sigma)+\eqn(\sigma,\sigma')\\&=&2k.
\end{array}
\end{equation}
As a consequence, we have
\begin{equation}\label{eq_dnsym}
\dn(\sigma,\sigma')\equiv \dn(\sigma',\sigma)\pmod 2.
\end{equation}
Consider the set 
\begin{equation}
\mathcal T(m,k)=\left\{v\in\mathbb N^{\S_{k}}: \sum_{\sigma\in\S_k}v_\sigma\sigma=mU\right\},
\end{equation}
and the surjective map $\mathfrak s:\Im_\pi\rightarrow \mathcal T(m,k)$ defined by $\mathfrak s(\sigma_1,\cdots,\sigma_{mk})=v$ with $v_\sigma=\#\{a:\sigma=\sigma_a\}$.
We call \emph{transport vector} of a \semlat square $c$, the vector $\mathfrak t(c)=\mathfrak s(\pi(c))$.
\begin{example}\label{ex_transport}
    Consider the following \semlat square
    $$c=\begin{array}{|c|c|c|}\hline
\{1,3\}&\{2,5\}&\{4,6\}\\\hline
\{2,5\}&\{4,6\}&\{1,3\}\\\hline
\{4,6\}&\{1,3\}&\{2,5\}\\\hline\end{array}$$
We have $\pi^{c,1}=\pi^{c,3}=(2\ 3)$, $\pi^{c,2}=\pi^{c,5}=(1\ 2)$,\ and $\pi^{c,4}=\pi^{c,6}=(1\ 3)$. So
$$
\mathfrak t(c)=\mathfrak s(\pi^{c,1},\pi^{c,2},\pi^{c,3},\pi^{c,4},\pi^{c,5},\pi^{c,6})=\left\{
\begin{array}{rcl}
\mathrm{id},(1\ 2\ 3), (1\ 3\ 2)&\longrightarrow &0\\
(1\ 2), (1\ 3), (2\ 3)&\longrightarrow &2.\\
\end{array}
\right.
$$
We check that $2(1\ 2)+2(1\ 3)+2(2\ 3)=\begin{pmatrix} 2&2&2\\2&2&2\\2&2&2 \end{pmatrix}$.
\end{example}

The transport class of $c$ is the set $\mathrm{TC}(c)=\{c':\mathfrak t(c')=\mathfrak t(c)\}$. From \eqref{eq_dnsym}, $c'\in\mathrm{TC}(c)$ implies $\varepsilon(c)=\varepsilon(c')$. Furthermore,
\begin{equation}
\#\mathrm{TC}(c)=\binom {mk}{\mathfrak t(c)},
\end{equation}
with $\binom {mk}v=\frac{(mk)!}{\prod_{\sigma\in\S_k}v_\sigma!}$ for any $v\in\mathcal T(m,k)$. Hence,
\begin{proposition}
We have
\[
\els(m,k)-\ols(m,k)=\sum_{v\in\mathcal T(m,k)}\binom{mk}v\varepsilon(v),
\]
with $\displaystyle\varepsilon(v)=\prod_{\{\sigma,\sigma'\}}(-1)^{v_\sigma v_{\sigma'}\dn(\sigma,\sigma')}$.
\end{proposition}
Note that the product is indexed by unordered pairs $\{\sigma,\sigma'\}$: each pair must be counted only once, since $\{\sigma,\sigma'\}=\{\sigma',\sigma\}$. Moreover, if $\sigma=\sigma'$, then $\dn(\sigma,\sigma')=0$ so excluding this case from the product makes no difference.
For any $\boldsymbol{\sigma}=(\sigma^1,\ldots,\sigma^{mk})\in\Im_\pi$, let
\begin{equation}
r_j(\boldsymbol{\sigma})
:=\min\{a\in\{1,\ldots,mk\}:\sigma^a(1)=j\},
\qquad 1\leq j\leq k.
\end{equation}
Then, for each $c\in\LS(m,k)$, we have :
\begin{equation}
c\in\operatorname{\NLS}(m,k)
\quad\Longleftrightarrow\quad
r_1(\pi(c))<r_2(\pi(c))<\cdots<r_k(\pi(c)).
\end{equation}
In other words :
\begin{equation}
\pi(\NLS(m,k))
=
\left\{
\boldsymbol{\sigma}\in\Im_\pi:
r_1(\boldsymbol{\sigma})<\cdots<r_k(\boldsymbol{\sigma})
\right\}.
\end{equation}
Indeed, by definition of $\pi$,
$
c_{1,j}=\{a:\pi^{c,a}(1)=j\}$,
and so
$
\min c_{1,j}=r_j(\pi(c)).
$
\begin{example}
Consider the \semlat square $c$ defined in Example \ref{ex_quasilatin}. We have
$\pi(c)=(\mathrm{id}, (2\ 3), (1\ 2), (1\ 2\ 3), (1\ 3\ 2), (1\ 3))$ and so
$r_1(\pi(c))=1 =\min\{1,2\} < r_2(\pi(c))=3=\min\{3,4\}<r_3(\pi(c))=5=\min\{5,6\}$. 
\end{example}
\begin{proposition}The restriction of $\mathfrak s$ to $\pi(\NLS(m,k))$ is surjective onto $\mathcal T(m,k)$. In other words,
$
\mathfrak s\bigl(\pi(\NLS(m,k))\bigr)=\mathcal T(m,k).
$
\end{proposition}
\begin{proof} The inclusion
$
\mathfrak s\bigl(\pi(\NLS(m,k))\bigr)\subseteq \mathcal T(m,k)
$
follows immediately from the definition of $\mathfrak s$.

Conversely, let $v\in \mathcal T(m,k)$. For each $j\in\{1,\ldots,k\}$, set
$
A_j=\{\sigma\in\S_k:\sigma(1)=j\}.
$
By the definition of $\mathcal T(m,k)$, we have
$\displaystyle
\sum_{\sigma\in A_j}v_\sigma=m.
$
 We can therefore construct a tuple
$\boldsymbol{\sigma}=(\sigma^1,\ldots,\sigma^{mk})$
by listing each permutation $\sigma\in\S_k$ exactly $v_\sigma$ times, in such a way that the permutations belonging to $A_1$ come first, followed by those belonging to $A_2$, and so on.
In particular,
$
\sigma^a(1)=j
$ for $
(j-1)m+1\leq a\leq jm$.
Now define an array $c=(c_{ij})$ by setting
$
c_{ij}=\{a\in\{1,\ldots,mk\}:\sigma^a(i)=j\}.
$
Since $v\in\mathcal T(m,k)$, we have
$\displaystyle
|c_{ij}|
=\sum_{\substack{\sigma\in\S_k\\\sigma(i)=j}}v_\sigma
=m$.
Moreover, each row and each column of $c$ partitions
$\{1,\ldots,mk\}$, since every $\sigma^a$ is a permutation. Thus
$c\in\LS(m,k)$.
By construction,
$
c_{1,j}=\{(j-1)m+1,\ldots,jm\},
$
so that
$
\min c_{1,1}<\min c_{1,2}<\cdots<\min c_{1,k}.
$
Hence $c\in\NLS(m,k)$.

Finally, the construction gives $\pi^{c,a}=\sigma^a$ for every
$a\in\{1,\ldots,mk\}$. Consequently,
$
\mathfrak s(\pi(c))=v,$
which proves the reverse inclusion and completes the proof.
\end{proof}
 As a consequence, every transport class contains a
normalized \semlat square. Since $\S_k$ acts freely on $\LS(m,k)$ and each
orbit contains exactly one normalized \semlat square,
\begin{equation}
\nels(m,k)-\nols(m,k)=\frac1{k!}\sum_{v\in\mathcal T(m,k)}\binom{mk}v\varepsilon(v).
\end{equation}
\subsection{Relative inversions}
Let $\sigma,\sigma'\in\S_k$, we define $\alpha(\sigma,\sigma')=\#\{i<j:\sigma(i)>\sigma'(j)\}$ and $\beta(\sigma,\sigma')=\#\{i>j:\sigma(i)>\sigma'(j)\}$.
A \emph{relative inversion} of $(\sigma,\sigma')$ is a pair $i<j$ such that $\sigma(i)>\sigma'(j)$ or $\sigma'(i)>\sigma(j).$ Hence the number of relative inversions for a couple $(\sigma,\sigma')$ is
\begin{equation}
\kappa(\sigma,\sigma')=\alpha(\sigma,\sigma')+\alpha(\sigma',\sigma)
\end{equation}
Notice that $\kappa$ is symmetric ({\it i.e.} $\kappa(\sigma,\sigma')=\kappa(\sigma',\sigma)$), and $\kappa(\sigma,\sigma)=2\#\inv(\sigma)$, where $\inv(\sigma)=\{i<j:\sigma(i)>\sigma(j)\}$ is the set of inversions in $\sigma$.\\
We have also
\begin{equation}
\alpha(\sigma,\sigma')+\beta(\sigma,\sigma')+\rdn(\sigma',\sigma)=\binom k2.
\end{equation}
Indeed,
\begin{equation}
    \begin{array}{rcl}
\alpha(\sigma,\sigma')+\beta(\sigma,\sigma')+\rdn(\sigma',\sigma)&=&
\displaystyle\sum_i\#\{j:\sigma'(j)<\sigma(i)\}=\sum_i\#\{j:j<\sigma(i)\}\\
&=&\displaystyle\sum_i(\sigma(i)-1)=\binom k2
    \end{array}
\end{equation}
Similarly,
\begin{equation}
    \alpha(\sigma',\sigma)+\beta(\sigma,\sigma')+\cdn(\sigma',\sigma)=\binom k2.
\end{equation}
We deduce that
\begin{equation}
    \kappa(\sigma,\sigma')=\alpha(\sigma,\sigma')+\alpha(\sigma',\sigma)\equiv
    \rdn(\sigma',\sigma)+\cdn(\sigma',\sigma)\pmod 2.
\end{equation}
But $ \rdn(\sigma',\sigma)+\cdn(\sigma',\sigma)=\dn(\sigma',\sigma)\equiv \dn(\sigma,\sigma')\pmod 2$. Hence, we have the following result
\begin{lemma}\label{lem_dnequivkappa}
\[
\dn(\sigma,\sigma')\equiv \kappa(\sigma,\sigma')\pmod 2.
    \]
\end{lemma}
    \begin{proposition}\label{prop_sgc2sgperm}
For any $c\in\LS(m,k)$ we have
\[\varepsilon(c)=(-1)^{m\binom k2}\prod_{a=1}^{mk}\varepsilon(\pi^{c,a}).\]
    \end{proposition}
    \begin{proof}
For any matrix $M$, we define $\Phi(M)=\sum_{i<i',j>j'}M[i,j]M[i',j']$. Let $M=\sum_a \pi^{c,a}$, we have
\begin{equation}
\begin{array}{rcl}
\Phi(M)&=&\displaystyle\sum_{i<i', j>j'}\sum_{a,b}\pi^{c,a}[i,j]\pi^{c,b}[i',j']\\
&=&\displaystyle\sum_{a,b}\#\{i<i':\pi^{c,a}(i)>\pi^{c,b}(i')\}\\
&=&\displaystyle\frac12\sum_{a,b}\kappa(\pi^{c,a},\pi^{c,b})\\
&=&\displaystyle\sum_a\#\inv(\pi^{c,a})+\sum_{a<b}\kappa(\pi^{c,a},\pi^{c,b}).
\end{array}    
\end{equation}
But $M=mU$ and so $\Phi(M)=m^2{\binom k2}^2$. So we deduce
\begin{equation}
\begin{array}{rcl}
\sum_{a<b}\dn(\pi^{c,a},\pi^{c,b})&\equiv&\displaystyle\sum_{a<b}\kappa(\pi^{c,a},\pi^{c,b})\pmod 2\\
&\equiv&\displaystyle m^2{\binom k2}^2-\sum_a\#\inv(\pi^{c,a})\pmod 2\\
&\equiv&\displaystyle m\binom k2+\sum_a\#\inv(\pi^{c,a}\pmod 2.
\end{array}
\end{equation}
We conclude by
\[
\varepsilon(c)=(-1)^{\sum_{a<b}\dn(\pi^{c,a},\pi^{c,b)}}=
(-1)^{ m\binom k2+\sum_a\#\inv(\pi^{c,a}}=(-1)^{m\binom k2}\prod_{a=1}^{mk}\varepsilon(\pi^{c,a}.)
\]
    \end{proof}
    In particular, the sign of a transport vector $v\in\mathcal T(m,k)$ is
$\varepsilon(v)=(-1)^{m\binom k2}\prod_{\sigma\in\S_k}\varepsilon(\sigma)^{v_\sigma}$. For $m=1$, Proposition~\ref{prop_sgc2sgperm} is the relation of Janssen \cite{Janssen1995} between the sign of a Latin square and the signs of its symbols.\\
This property allows us to write the difference between the number of even \semlat squares and the number of odd \semlat squares as a constant term.
\begin{theorem}\label{thm_AT2CT}
Let us define  $X=(x_{i,j})_{1\leq i,j\leq k}$, a matrix whose entries are formal variables. The number $\els(m,k)-\ols(m,k)$ can be expressed as the constant term of a Laurent polynomial :
    \[
    \els(m,k)-\ols(m,k)=(-1)^{m\binom k2}\CT\frac{\det X^{mk}}{\prod_{i,j}x^m_{i,j}}.
    \]
\end{theorem}
\begin{proof}
Applying Proposition \ref{prop_sgc2sgperm}, we find
\begin{equation}
\els(m,k)-\ols(m,k)=(-1)^{m\binom k2}\sum_{\mathbf \sigma\in\Im_\pi}\prod_{a=1}^{mk}\varepsilon(\sigma^a).
\end{equation}
On the other hand, we have
\begin{equation}\det X=\sum_{\sigma}\varepsilon(\sigma)x_{1,\sigma(1)}\cdots x_{k,\sigma(k)}\end{equation}
The Cauchy formula for the product of formal series gives that the coefficient of the monomial $\prod_{i,j}x_{i,j}^m$ in the expansion of $\det X^{mk}$ is 
\begin{equation}
\sum_{\sigma_1,\dots,\sigma_{mk}\in\S_k\atop
\forall i,j, \#\{\ell:\sigma_\ell(i)=j\}=m}\prod_{\ell}\varepsilon(\sigma_\ell).
\end{equation}
Since $\Im_\pi=\{\sigma_1,\dots,\sigma_{mk}\in\S_k:
\forall i,j, \#\{\ell:\sigma_\ell(i)=j\}=m\}$, we obtain the result.
\end{proof}
For $m=1$, Theorem~\ref{thm_AT2CT} is the classical expression of the Alon--Tarsi number as a coefficient of $\det(X)^k$ \cite{KumarLandsberg2015,Kimoto2021}.
\subsection{The generalized Alon--Tarsi conjecture and the Glynn theorem}
The Glynn theorem \cite{Glynn} (see also \cite{IS,Kimoto2021}) states the following : 
Let $p$ be a prime number and let $( \ell_{ij})$ be a $k\times k$ matrix of
non-negative integers whose rows and columns have sum $p-1$. Then the
coefficient $C$ of $\prod_{i,j}x_{ij}^{\ell_{ij}}$ in $\det(X)^{p-1}$ satisfies
$\big(\prod_{i,j}\ell_{ij}!\big)\,C\equiv(-1)^k\pmod p$.\\
Applying this result to Theorem \ref{thm_AT2CT}, setting $\ell_{ij}=m$, we obtain
\begin{corollary}\label{cor_ATandglynn}
Let $m$ and $k$ be such that $p=mk+1$ is a prime number. Then
\[
(m!)^{k^2}(\els(m,k)-\ols(m,k))\equiv(-1)^{k+mk(k-1)/2}\pmod p .
\]
In particular $\els(m,k)-\ols(m,k)\neq0$.
\end{corollary}
By Dirichlet's theorem on primes in arithmetic progressions (see {\it e.g.} \cite{Apostol}), for every $k$
there are infinitely many $m$ such that $mk+1$ is prime, and for every $m$
there are infinitely many $k$ such that $mk+1$ is prime. For these pairs,
$\els(m,k)-\ols(m,k)\neq0$. When $k\geq3$ and $mk+1$ is composite, some coefficients of $\det(X)^{mk}$ vanish \cite{IS}.
\begin{example}
Setting $(m,k)=(1,4)$ gives $p=5$ and
$\els(1,4)-\ols(1,4)=576\equiv1\pmod 5$.\\
The pair $(m,k)=(2,3)$ gives $p=7$,
$(2!)^9=512\equiv1\pmod 7$ and $\els(2,3)-\ols(2,3)=-540\equiv-1\pmod 7$, in
accordance with the sign $(-1)^{3+6}=-1$.
\end{example}
 Note that the congruence gives the
non-vanishing property but not the sign.

\section{Hyperpfaffians and  \semlat squares\label{sec_hyperpfaffLatin}}

\subsection{Generalized Gherardelli theorem}
Let $\mathcal A^{n}$ be the antisymmetric
$n^{\otimes n}$ tensor with $\mathcal A^{n}_{1,\dots,n}=1$.

\begin{proposition}\label{prop:LQ}
We have
$\displaystyle
\Pf m\left(\mathcal A^{mk}\right)
=\nels(m,k)-\nols(m,k)$.
\end{proposition}

\begin{proof}
From the definition of $\mathcal A$, we have \begin{equation}\Omega_m(\mathcal A^{mk})=\sum\varepsilon(\tau)\,
\eta^{(1)}_{\{\tau(1),\dots,\tau(m)\}}\cdots
\eta^{(k)}_{\{\tau((k-1)m+1),\dots,\tau(km)\}}\end{equation}
where the sum is over the permutations $\tau\in \S_{mk}$ such that $\tau((j-1)m+1)<\cdots<\tau(jm)$ for each $1\leq j\leq k$. Hence
\begin{equation}\label{eq_prop411}
    \Omega_m(\mathcal A^{mk})^k=\sum\varepsilon(\tau_1)\cdots\varepsilon(\tau_k)\,\prod_{i=1}^k
\eta^{(1)}_{\{\tau_i(1),\dots,\tau_i(m)\}}\cdots
\eta^{(k)}_{\{\tau_i((k-1)m+1),\dots,\tau_i(km)\}}
\end{equation}
where the sum is over the $k$-tuples of permutations $(\tau_1,\dots,\tau_k)\in\S_{mk}^k$ satisfying 
$\tau_i((j-1)m+1)<\cdots<\tau_i(jm)$ for each $1\leq i,j\leq k$. Notice that the non vanishing terms in the right hand side of \eqref{eq_prop411} are such that the array
\begin{equation}
    \begin{array}{|c|c|c|c|}
    \hline\{\tau_1(1),\dots,\tau_1(m)\}&\{\tau_1(m+1),\dots,\tau_1(2m)\}&\cdots&\{\tau_1((k-1)m+1),\dots,\tau_1(km)\}\\
\hline\{\tau_2(1),\dots,\tau_2(m)\}&\{\tau_2(m+1),\dots,\tau_2(2m)\}&\cdots&\{\tau_2((k-1)m+1),\dots,\tau_2(km)\}\\\hline
\vdots&\vdots&&\vdots\\
\hline\{\tau_k(1),\dots,\tau_k(m)\}&\{\tau_k(m+1),\dots,\tau_k(2m)\}&\cdots&\{\tau_k((k-1)m+1),\dots,\tau_k(km)\}\\\hline
    \end{array}
\end{equation}
is a $(m,k)$-\semlat square. It follows that
\begin{equation}
\begin{array}{rcl}
\Omega_m(\mathcal A^{mk})^k&=&\displaystyle\sum_{c\in\LS}\varepsilon(\sigma_c^{1,-})\cdots\varepsilon(\sigma_c^{k,-})\,\prod_{i=1}^k
\eta^{(1)}_{c[i,1]}\cdots
\eta^{(k)}_{c[i,k]}\\
&=&\displaystyle\sum_{c\in\LS}\varepsilon(\sigma_c^{1,-})\cdots\varepsilon(\sigma_c^{k,-})\,\prod_{j=1}^k
\eta^{(j)}_{c[1,j]}\cdots
\eta^{(j)}_{c[k,j]}.
\end{array}\end{equation}
But for each $1\leq j\leq k$, we have $\eta^{(j)}_{c[1,j]}\cdots
\eta^{(j)}_{c[k,j]}=\varepsilon(\sigma_c^{-,j})\eta^{(j)}_{\{1,\dots,mk\}}$.
Hence,
\begin{equation}
\Omega_m(\mathcal A^{mk})^k=\displaystyle\sum_{c\in\LS}\varepsilon(c)\omega_{(\{1,\dots,km\},\dots,\{1,\dots,km\})}=(\els(m,k)-\ols(m,k))\omega_{(\{1,\dots,km\},\dots,\{1,\dots,km\})}.
\end{equation}
On the other hand 
 Equality \eqref{eq_altpfaf} gives
 \begin{equation}
\Omega_m(\mathcal A^{mk})^k=k!\Pf m \mathcal A^{mk}\omega_{(\{1,\dots,km\},\dots,\{1,\dots,km\})}.
 \end{equation}
 Hence, we obtain
 \begin{equation}
     \Pf m \mathcal A^{mk}=\frac1{k!}(\els(m,k)-\ols(m,k))=\nels(m,k)-\nols(m,k)
 \end{equation}
\end{proof}

For $m=1$, $\LS(1,k)$ is the set of $k\times k$ Latin squares and we recover
Gherardelli's identity
$\Det(\mathcal A^{k})=\frac1{k!}\sum_{c\in \LS(1,k)}\varepsilon(c)$
\cite{Ghe} (see also \cite{Zappa}), whose right-hand side is the Alon--Tarsi constant \cite{AT}; {see also \cite{BBL,LT2} for the closely related circle of Hankel hyperdeterminants, rectangular Jack polynomials and even powers of the Vandermonde.} The first values of $\frac1{(k-1)!}\Pf m\mathcal A^{mk}=\frac1{(k-1)!}(\nels(m,k)-\nols(m,k))$ are collected in Table~\ref{tab_pfa}.

\subsection{Hyperpfaffian minors of $\mathcal A^{mk}$}
Let $I=(I^{(1)},\dots,I^{(k)})$ be a $k$-tuple of subsets of $\{1,\dots,mk\}$ of cardinality $\ell m$ with $1\leq \ell\leq k$. The $I$-\emph{type} of $a\in\{1,\dots,mk\}$ is the set $\Itype I(a)=\{i\in\{1,\dots,k\}\mid a\in I^{(i)}\}$. We say that $I$ is \emph{balanced} if $\#\Itype I(a)=\ell$ for each $a\in\{1,\dots,mk\}$.\\
The following result provides a necessary condition for the non-vanishing of the  hyperpfaffian minor.
\begin{proposition}\label{prop-balanced}
If $\Pf m \mathcal{A}^{mk}[I]\neq 0$ then $I$ is balanced.
\end{proposition}
\begin{proof}
For any permutation $\sigma\in\S_{mk}$, we set $B^\sigma_s=\{\sigma((s-1)m+1),\dots, \sigma(sm)\}$.\\
By definition we have
\begin{equation}\label{eq_OmegaA}
\Omega_m(\mathcal A^{mk})=\sum_\sigma \varepsilon(\sigma)\mu_\sigma,
\end{equation}
where the sum runs over all permutations $\sigma\in\S_{mk}$ satisfying
$\sigma(1)<\cdots <\sigma(m)$, $\sigma(m+1)<\cdots <\sigma(2m)$, $\dots$, $\sigma((k-1)m+1)<\cdots<\sigma(km)$, and
\begin{equation}\mu_\sigma=\prod_{i=1}^k\eta^{(i)}_{B^\sigma_i}.\end{equation}


For every $a\in\{1,\dots,mk\}$, we write $\pos_\sigma(a)=s$ if $a\in B^\sigma_s$, and define
\begin{equation}\label{eq_mu'}
\mu'_{\sigma}=\eta^{(\pos_\sigma(1))}_1\eta^{(\pos_{\sigma}(2))}_2\cdots \eta^{(\pos_\sigma(mk))}_{mk}.
\end{equation}
For any $\sigma$ contributing to the sum \eqref{eq_OmegaA}, we have
\begin{equation}\label{eq_mu2mu'}
\mu_\sigma=\mu'_\sigma.
\end{equation}
Indeed, the passage from $\mu_\sigma$ to $\mu'_{\sigma}$ is obtained by swapping variables with different exponents because the relative order of variables with the same exponent is preserved. Since variables with different exponents commute, this passage introduces no sign and Equality \eqref{eq_mu2mu'} follows. \\
Hence, for each $a\in \{1,\dots,mk\}$, each monomial in the expansion of $\Omega_m(\mathcal A^{mk})^\ell$ admits a factor under the form $\eta_{a}^{(s_1)}\cdots\eta_a^{(s_\ell)}$ with $\#\{s_1,\dots,s_\ell\}=\ell$.\\
In
\begin{equation}
\Pf {m}\mathcal A^{mk}[I]=\frac1{\ell!}\int_I\Omega_m(\mathcal A^{mk})^\ell,
\end{equation}
the operator $\int_I$ selects the monomial which is the product of the variables $\eta_a^{(s)}$ with $a\in I^{(s)}$ and $s\in\{1,\dots,k\}$. Each $a$ appears exactly $\ell$ times in each  monomial of $\Omega_m(\mathcal A^{mk})^\ell$. So the monomial occurs only if $\#\Itype I(a)=\ell$ for each $a$. Hence, if $\Pf {m}\mathcal A^{mk}[I]\neq 0$ then the sequence $I$ is balanced.
\end{proof}
Let $T\subset \{1,\dots,k\}$, we define $\match_{I}(T)=\{a\in\{1,\dots,mk\}:\Itype I(a)=T\}$.
If $I$ is balanced, then $\match_I(T)$ is empty unless $\#T=\ell$, and the numbers $\#\match_I(T)$, where $T$ runs over the $\ell$-subsets of $\{1,\dots,k\}$, satisfy the system of equations
\begin{equation}\label{eq_sysbal}
\sum_{i\in T}\#\match_I(T)=\#I^{(i)}=\ell m,\mbox{ for each }i\in\{1,\dots,k
\}.
\end{equation}
Let $\sigma\in\S_{mk}$, for $I=(I^{(1)},\dots,I^{(k)})$, we define $\sigma\cdot I=(\sigma\cdot I^{(1)},\dots,\sigma\cdot I^{(k)})$ with $\sigma\cdot\{a_1,\dots,a_\ell\}=\{\sigma(a_1),\dots,\sigma(a_\ell)\}$.\\
A hyperpfaffian minor of $\mathcal A^{mk}$ is invariant, up to a sign, under a relabeling of the indices.

\begin{proposition}\label{prop-renumer}
We have
\[\Pf m\mathcal A^{mk}[\sigma\cdot I]=(-1)^h\varepsilon(\sigma)^\ell\Pf m\mathcal A^{mk}[I],\]
with 
\[\displaystyle h=\displaystyle\sum_{i=1}^k\#\{(a,b) : a,b\in I^{(s)}, a<b, \sigma(a)>\sigma(b)\}=\sum_{a<b, \sigma(a)>\sigma(b)}\#(\Itype I(a)\cap \Itype I(b)).\]
\end{proposition}
\begin{proof}
If $I$ is unbalanced then, from Proposition \ref{prop-balanced}, the statement is trivial.\\
We suppose now that $I$ is balanced.
Consider the homomorphism $\varphi_\sigma$ defined by $\varphi_\sigma(\eta^{(i)}_a)=\eta^{(i)}_{\sigma(a)}$. The antisymmetry of $\mathcal A^{mk}$ implies
$
\varphi_\sigma\left(\Omega_m\mathcal A^{mk}\right)=\varepsilon(\sigma) \Omega_m\mathcal A^{mk}.
$ and so $\varphi_\sigma\left(\left(\Omega_m\mathcal A^{mk}\right)^\ell\right)=\varepsilon(\sigma)^\ell\left(\Omega_m\mathcal A^{mk}\right)^\ell$.\\
Acting by $\int_{\sigma\cdot I}$ is equivalent to apply the differential operator $d\eta^{(s)}_{\sigma\cdot I^{(s)}}$. So for any polynomial $f$, which is homogeneous of degree $\ell m$ in each family, we have
\begin{equation}\label{eq_phiint}
\int_{\sigma\cdot I}\varphi_\sigma(f)=(-1)^h\int_If,
\end{equation}
where $h=\displaystyle\sum_{s=1}^k\#\{(a,b) : a,b\in I^{(s)}, a<b, \sigma(a)>\sigma(b)\}$. Indeed, if $I^{(s)}=\{i^s_1<i^s_2<\cdots<i_{\ell m}^s\}$, then we have 
\begin{equation}
    d\eta_{\sigma(i_{\ell m}^s)}^{(s)}\cdots d\eta_{\sigma(i_1^s)}^{(s)}=(-1)^{h_s}d\eta^{(s)}_{\sigma\cdot I^{(s)}},
\end{equation}
with $h_s=\#\{(a,b) : a,b\in I^{(s)}, a<b, \sigma(a)>\sigma(b)\}.$ Hence,
\begin{equation}
\begin{array}{rcl}
    d\eta^{(s)}_{\sigma\cdot I^{(s)}}\cdot\varphi_{\sigma}(\eta^{(s)}_{I^{(s)}})&=& d\eta^{(s)}_{\sigma\cdot I^{(s)}}\cdot\eta_{\sigma(i_1^s)}^{(s)}\cdots \eta_{\sigma(i_{\ell m}^s)}^{(s)}\\
    &=&(-1)^{h_s} d\eta_{\sigma(i_{\ell m}^s)}^{(s)}\cdots d\eta_{\sigma(i_1^s)}^{(s)}\cdot\eta_{\sigma(i_1^s)}^{(s)}\cdots \eta_{\sigma(i_{\ell m}^s)}^{(s)}\\
    &=&(-1)^{h_s} =(-1)^{h_s} d\eta^{(s)}_{I^{(s)}}\eta^{(s)}_{I^{(s)}}.
    \end{array}
\end{equation}
The families of Grassmann variables commute the one with the others, hence by linearity we obtain \eqref{eq_phiint} (the sign comes from $h=\sum_sh_s$).
In particular, we have
\begin{equation}
\Pf m\mathcal A^{mk}[\sigma\cdot I]=\frac1{\ell!}\int_{\sigma\cdot I}\left(\Omega_m\mathcal A^{mk}\right)^\ell = \frac1{\ell!}\varepsilon(\sigma)^\ell\int_{\sigma\cdot I}\varphi_\sigma\left(\left(\Omega_m\mathcal A^{mk}\right)^\ell\right)=(-1)^h\varepsilon(\sigma)^\ell\Pf m\mathcal A^{mk}[I].
\end{equation}
To conclude we remark  that 
\begin{equation}\{(i,a,b) : a,b\in I^{(i)}, a<b, \sigma(a)>\sigma(b)\}=\bigcup_{a<b, \sigma(a)>\sigma(b)}\{(i,a,b):i\in\Itype I(a)\cap \Itype I(b)\}.\end{equation} The result follows from the fact that the number of elements of the set of the left hand side is $\sum_sh_s=h$ and the number of elements of the set of the right hand side is $\sum_{a<b,\sigma(a)>\sigma(b)}\#\Itype I(a)\cap\Itype I(b).$
\end{proof}
\subsection{Products of complementary hyperpfaffian minors}
When $k$ is even, Theorem~\ref{Laplace} applied with $n'=\ell=k/2$ gives
\begin{equation}\label{eq:ATLaplace}
\binom{k}{\ell}\Pf m\left(\mathcal A^{mk}\right)
=\sum (-1)^{\llbracket I\rrbracket}
\Pf m\left(\mathcal A^{mk}[I]\right)\Pf m\left(\mathcal A^{mk}[J]\right),
\end{equation}
with the balanced cardinalities
$\mathrm{card}(I^{(s)})=\mathrm{card}(J^{(s)})=km/2$.
The hypothesis that $k$ is even cannot be dropped, since
$\Pf 2(\mathcal A^{6})=-90$.
For $k=2$, every non-zero term of \eqref{eq:ATLaplace} is a square. Indeed,
with $\ell=1$ the term is non-zero only when $I^{(2)}=\bar I^{(1)}$. Then
$J^{(1)}=I^{(2)}$, $J^{(2)}=I^{(1)}$, and the term equals
$(-1)^{m}\,\varepsilon(I^{(1)},\bar I^{(1)})\,\varepsilon(\bar I^{(1)},I^{(1)})
=(-1)^{m+m^2}=1$. This suggests that we should investigate the following property in detail.

\begin{definition}\label{ConjSquares}
Let {$k$ be even}. We say that the $(m,k)$ statisfies the \emph{positive duality property} if every pair $(I,J)$ contributing a non-zero term to~\eqref{eq:ATLaplace} satisfies
$(-1)^{\llbracket I\rrbracket}\Pf m(\mathcal A^{mk}[I])\,\Pf m(\mathcal A^{mk}[J])
\geq 0$. In that case, $\Pf m(\mathcal A^{mk})\geq 0$.
\end{definition}

	This property is a generalization of a weak version of a claim in Zappa's proof of his Proposition 1~\cite{Zappa} stating that
	$(-1)^{\llbracket I\rrbracket}\Pf m(\mathcal A^{mk}[I])\,\Pf m(\mathcal A^{mk}[J])
	=\Pf m(\mathcal A^{mk}[I])^2$.
	Glynn~\cite{Glynn} pointed out a gap in that proof. More importantly, the following example shows that the positive duality does not hold for every pair $(m,k)$.
	\begin{example}\label{ex_counterexGlynn}
	For the case $(m,k)=(1,12)$, consider the contributing pair $(I,J)$ given by	
	\[\begin{array}{rcl} I &=& \Big(\{1,2,3,5,6,7\}, \{2,3,5,6,7,10\}, \{3,4,5,6,7,8\}, \{4,5,6,7,8,9\},
	\{4,5,6,8,9,10\},\\
	&& \{6,7,8,9,10,11\}, \{7,8,9,10,11,12\}, \{1,4,8,9,11,12\},
	\{1,2,9,10,11,12\},\\
	&& \{1,2,3,10,11,12\}, \{1,2,3,4,11,12\}, \{1,2,3,4,5,12\}\Big)
	\end{array}\]
	and
\[ \begin{array}{rcl}J &=& \Big(\{4,8,9,10,11,12\}, \{1,4,8,9,11,12\}, \{1,2,9,10,11,12\}, \{1,2,3,10,11,12\},\\
	&&
\{1,2,3,7,11,12\}, \{1,2,3,4,5,12\}, \{1,2,3,4,5,6\}, \{2,3,5,6,7,12\}, \\&&
\{3,4,5,6,7,8\}, \{4,5,6,7,8,9\}, \{5,6,7,8,9,10\}, \{6,7,8,9,10,11\}\Big).
\end{array}\]
Direct computations give
	$\left|\Pf {1}\mathcal A^{12}[I]\right| = 42 827 776$, and $\left|\Pf{1}\mathcal A^{12}[J]\right| = 425 984$ with opposite signs,
	so $\Pf1\mathcal A^{12}[I]\Pf1\mathcal A^{12}[J] < 0$. Since $\llrr I=12\binom 72+6\binom{13}2=720$ is even, the corresponding term in~\eqref{eq:ATLaplace} is negative.
	\end{example}
\begin{remark}\label{rem_strpos}

If $(m,k)$ satisfies the positive duality property  (Definition~\ref{ConjSquares}) then
$\els(m,k)-\ols(m,k)\geq 0$.

Furthermore, in that case if there exists one contributing pair $(I,J)$ such that $\Pf m(\mathcal A^{mk}[I])\neq 0$ then $\els(m,k)-\ols(m,k)> 0$.
\end{remark}
To illustrate the purpose, let us consider the case $k=4$. 
Consider the system \eqref{eq_sysbal}. 
In the case we are considering here $k=4$ and $\ell=2$ and we have the system
\begin{equation}
\left\{\begin{array}{l}
\#\match_I(\{1,2\})+\#\match_I(\{1,3\})+\#\match_I(\{1,4\})=2m,\\
\#\match_I(\{1,2\})+\#\match_I(\{2,3\})+\#\match_I(\{2,4\})=2m,\\
\#\match_I(\{1,3\})+\#\match_I(\{2,3\})+\#\match_I(\{3,4\})=2m,\\
\#\match_I(\{1,4\})+\#\match_I(\{2,4\})+\#\match_I(\{3,4\})=2m.
\end{array}\right.
\end{equation}
This implies $\#\match_I(\{1,2\})=\#\match_I(\{3,4\})$, $\#\match_I(\{1,3\})=\#\match_I(\{2,4\})$,\\ and $\#\match_I(\{1,4\})=\#\match_I(\{2,3\})$. So we have 
\begin{equation}\label{eq_match}\#\match_I(T)=\#\match_I(\overline T),\mbox{ for any }T\in\binom{\{1,2,3,4\}}2,
\end{equation} with $\overline T:=\{1,2,3,4\}\setminus T$.
\begin{example}\label{ex_match1}
    Consider the case $k=m=4$ and the balanced $4$-tuple $I=(I^{(1)},I^{(2)},I^{(3)},I^{(4)})$ with $I^{(1)}=\{1,2, 5,6, 9,10,11,12\}$, $I^{(2)}=\{1,2, 7,8, 13,14,15,16\}$, $I^{(3)}=\{3,4, 5,6, 13,14,15,16\}$, and $I^{(4)}=\{3,4, 7,8, 9,10,11,12\}.$
    We have $\match_I(\{1,2\})=\{1,2\}$, $\match_I(\{1,3\})=\{5,6\}$, $\match_I(\{1,4\})=\{9,10,11,12\}$,
    $\match_I(\{2,3\})=\{13,14,15,16\}$, $\match_I(\{2,4\})=\{7,8\}$, and $\match_I(\{3,4\})=\{3,4\}$.
\end{example}

The possible $I$-types for an element $a\in\{1,\dots,4m\}$ are the subsets $T\in\binom{\{1,2,3,4\}}2$, and there are only $3$ possible couples $\{T,\overline T\}$. We denote by 
\begin{equation}\mathcal C_I=\{\{\{1,2\},\{3,4\}\}, \{\{1,3\},\{2,4\}\}, \{\{1,4\},\{2,3\}\}\},\end{equation} the set of these couples. For any  $\{T,\overline T\}\in\mathcal C_I$, Equality \eqref{eq_match} implies there exists a one to one correspondence $\phi_{I,T}$ between $\match_I(T)$ and $\match_I(\overline T)$. Since the non empty sets $\match_I(T)$ partition $\{1,\dots,4m\}$, the set $\mathcal D_I=\{\{a,\phi_{I,T}(a)\}:a\in\match_I(T), 1\in T\in\binom{\{1,2,3,4\}}2\}$ is a partition of $\{1,\cdots,4m\}$ into couples.
We arbitrarily number the elements of $\mathcal D_I=\{\mathfrak c_1,\cdots,\mathfrak c_{2m}\}$. For each $i\in\{1,\dots,2m\}$,  we have $\mathfrak c_i=\{a,b\}$ with $\Itype I (a)=\overline{\Itype I(b)}$. 
We set $\mathfrak c_i=\{a_i,b_i\}$ with $1\in\Itype I(a_i)$ and
we consider the permutation $\sigma\in\S_{4m}$ such that $\sigma(a_i)=2i-1$ and $\sigma(b_i)=2i$.
Remarking that $\Itype {\sigma\cdot I}(a)=\{i\in\{1,2,3,4\}:a\in \sigma\cdot I^{(i)}\}=\{i\in\{1,2,3,4\}:\sigma^{-1}(a)\in I^{(i)}\}=\Itype I(\sigma^{-1}(a))$, we obtain
\begin{equation}
\Itype {\sigma\cdot I}(2i-1)=\Itype I(a_i)\mbox{ and }\Itype {\sigma\cdot I}(2i)=\Itype I(b_i).
\end{equation}
\begin{example}\label{ex_match2}
    Consider the balanced $4$-tuple $I=(I^{(1)},I^{(2)},I^{(3)},I^{(4)})$ defined in Example \ref{ex_match1}. For any $T\in\binom{\{1,2,3,4\}}2$ with $1\in T$, we choose an arbitrary bijection $\phi_{I,T}: \match_I(T)\rightarrow \match_I({\overline T})$. For instance
    \[
\begin{array}{|c|ccc|}
    \hline &T=\{1,2\}&T=\{1,3\}&T=\{1,4\}\\\hline
    \phi_{I,T}&\begin{array}{rcl}1&\longrightarrow4\\
    2&\longrightarrow 3\end{array}&
    \begin{array}{rcl}5&\longrightarrow7\\
    6&\longrightarrow 8\end{array}&\begin{array}{rcl}9&\longrightarrow14\\
    10&\longrightarrow 16 \\
    11&\longrightarrow 13\\
    12&\longrightarrow 15\end{array}\\\hline
 \end{array}  
    \]
We have
\[
\mathcal D_I=\{\{1,4\},\{2,3\},\{5,7\},\{6,8\},\{9,14\},\{10,16\},\{11,13\},\{12,15\}\}.
\]
We choose a labeling for these couples. For instance
\[
a_1={\color{blue}1},\ a_2={\color{blue}2},\ a_3={\color{blue}5},\ a_4={\color{blue}6},\ a_5={\color{blue}9},\ a_6={\color{blue}10},\ a_7={\color{blue}11},\mbox{ and } a_8={\color{blue}12}\color{black}.
\]
This implies
\[
b_1={\color{red} 4},\ b_2={\color{red}3},\ b_3={\color{red}7},\ b_4={\color{red}8},\ b_5={\color{red}14},\ b_6={\color{red}16},\ b_7={\color{red}13},\mbox{ and } b_8={\color{red}15}\color{black}.
\]
Written as the word of its images, the permutation $\sigma$ reads
\[
\sigma = \color{blue}1\ \color{blue}3\ \color{red}4\ \color{red}2\ \color{blue}5\ \color{blue}7\ \color{red}6\ \color{red}8\ \color{blue}9\ \color{blue}11\ \color{blue}13\ \color{blue}15\ \color{red}14\ \color{red}10\ \color{red}16\ \color{red}12\color{black}.
\]
We have
\[\begin{array}{ll}
\sigma\cdot I^{(1)}=\{1,3,5,7,9, 11, 13,15\},&\sigma\cdot I^{(2)}=\{1,3,6, 8,14,10,16,12\}\\
\sigma\cdot I^{(3)}=\{4,2,5,7,14,10,16,12\},&\mbox{and }\sigma\cdot I^{(4)}=\{4,2,6,8,9,11,13,15\}.
\end{array}
\]
We observe that $\sigma(6)=7$ and $\Itype {\sigma\cdot I}(7)=\{1,3\}=\Itype I(6).$
\end{example}
Let us denote by $\tau=(1\ 2)(3\ 4)\cdots (4m-1\ 4m)$ the involution that transposes each $2i-1$ with $2i$ for $1\leq i\leq 2m$. Recall that $J=\big(J^{(1)},J^{(2)},J^{(3)},J^{(4)}\big)=\big(\overline{I^{(1)}},\overline{I^{(2)}},\overline{I^{(3)}},\overline{I^{(4)}}\big)$. Let us set also $I'=(I'^{(1)},I'^{(2)},I'^{(3)},I'^{(4)})=\sigma\cdot I$ and $J'=(J'^{(1)},J'^{(2)},J'^{(3)},J'^{(4)})=\big(\overline{I'^{(1)}},\overline{I'^{(2)}},\overline{I'^{(3)}},\overline{I'^{(4)}}\big)$. So we have $\sigma\cdot J=J'$ and $\tau\cdot J'=I'$.
\begin{example}\label{ex_match3}
    Let us continue Example \ref{ex_match2}. We have
    \[\begin{array}{ll}
 J^{(1)}=\{3,4,7,8,13,14,15,16\},& J^{(2)}=\{3,4,5,6,9,10,11,12\}\\
 J^{(3)}=\{1,2,7,8,9,10,11,12\},&\mbox{and } J^{(4)}=\{1,2,5,6,13,14,15,16\}.
    \end{array}\]
Observe that
  \[\begin{array}{ll}
\sigma\cdot J^{(1)}=\{2,4,6,8,10, 12, 14,16\}=J'^{(1)},&\sigma\cdot J^{(2)}=\{4,2,5,7,9,11,13,15\}=J'^{(2)}\\
\sigma\cdot J^{(3)}=\{1,3,6,8,9,11,13,15\}=J'^{(3)},&\mbox{and }\sigma\cdot J^{(4)}=\{1,3,5,7,10,12,14,16\}=J'^{(4)}.
\end{array}
\]  
and
 \[\begin{array}{ll}
\tau\cdot J'^{(1)}=\{1,3,5,7,9, 11, 13,15\}=I'^{(1)},&\tau\cdot J'^{(2)}=\{3,1,6,8,10,12,14,16\}=I'^{(2)}\\
\tau\cdot J'^{(3)}=\{2,4,5,7,10,12,14,16\}=I'^{(3)},&\mbox{and }\tau\cdot J'^{(4)}=\{2,4,6,8,9,11,13,15\}=I'^{(4)}. 
\end{array}
\]
\end{example}
From Proposition \ref{prop-renumer}, we have 
$\Pf m\mathcal A^{4m}[J']=\Pf m\mathcal A^{4m}[\tau I']=(-1)^h\varepsilon(\tau)^2\Pf m\mathcal A^{4m}[I']$
where $\displaystyle h=\sum_{a<b,\ \tau(a)>\tau(b)}\#\big(\Itype {I'}(a)\cap\Itype {I'}(b)\big)$. The pairs $a<b$ such that $\tau(a)>\tau(b)$ are the pairs $(2i-1,2i)$, and the $I'$-types of $2i-1$ and $2i$ are complementary. Hence $h=0$. As a consequence,
\begin{equation}\label{eq_J'2I'}
\Pf m\mathcal A^{4m}[J']=\Pf m\mathcal A^{4m}[I'].
\end{equation}
In the same way, Proposition \ref{prop-renumer}, gives
\begin{equation}\label{eq_pfsigmaI2pfI}
\Pf m\mathcal A^{4m}[\sigma\cdot I]=(-1)^{h_I}\Pf m\mathcal A^{4m}[I]   
    \mbox{ and }\Pf m\mathcal A^{4m}[\sigma\cdot J]=(-1)^{h_J}\Pf m\mathcal A^{4m}[J]   
\end{equation}
with 
\begin{equation}
h_I=\sum_{a<b,\ \sigma(a)>\sigma(b)}\#(\Itype I(a)\cap\Itype I(b))\mbox{ and }
h_J=\sum_{a<b,\ \sigma(a)>\sigma(b)}\#(\overline{\Itype I(a)}\cap\overline{\Itype I(b)}),
\end{equation}
because $J=\overline I$ and for each $1\leq a\leq 4m$, $\Itype J(a)=\overline{\Itype I(a)}$.\\
But $\overline{\Itype I(a)}\cap\overline{\Itype I(b)}=\overline{\Itype I(a)\cup \Itype I(b)}$ and, since $\#\Itype I(a)=\#\Itype I(b)=2$, we have $\#(\Itype I(a)\cup \Itype I(b))=4-\#(\overline{\Itype I(a)}\cap \overline{\Itype I(b)})$. We deduce that $\#(\overline{\Itype I(a)}\cap\overline{\Itype I(b)})=4-\#(\Itype I(a)\cup \Itype I(b)=4-(4-\#(\Itype I(a)\cap\Itype I(b)))=\#(\Itype I(a)\cap\Itype I(b))$. So 
\begin{equation}\label{eq_hIhJ}h_I=h_J.\end{equation}
Equations \eqref{eq_J'2I'}, \eqref{eq_pfsigmaI2pfI}, and \eqref{eq_hIhJ} imply
\begin{equation}\label{eq_PFIJ2PFI}
    \Pf m\mathcal A^{4m}[I]\Pf m\mathcal A^{4m}[J]=\left(\Pf m\mathcal A^{4m}[I]\right)^2.
\end{equation}
From Theorem \ref{Laplace}, it remains to compute the sign 
$(-1)^{\llbracket I\rrbracket}$ with
\begin{equation}\label{eq_signk4}
\llbracket I\rrbracket=4\binom{2m+1}2+\sum_{i=1}^4\sum_{a\in I^{(i)}}a=4\binom{2m+1}2+2\sum_{a=1}^{4m}a\equiv 0\pmod 2
\end{equation}
because $I$ is balanced.\\
From \eqref{eq_PFIJ2PFI} and \eqref{eq_signk4}, we deduce that the posititive duality property holds for $k=4$.
\begin{proposition}\label{prop_Squaresk=4}
For every $m\geq1$,
\[
6\,\Pf m(\mathcal A^{4m})=\sum_I \Pf m(\mathcal A^{4m}[I])^2,
\]
where the sum runs over the balanced $4$-tuples $I$ of subsets of
$\{1,\dots,4m\}$ of cardinality $2m$. Hence \begin{equation}\els(m,4)-\ols(m,4)\geq 0.\end{equation}
\end{proposition}
We need the following lemma
\begin{lemma}\label{lem_AABB}
Let $I=(\{1,\dots,2m\},\{1,\dots,2m\},\{2m+1,\dots,4m\},\{2m+1,\dots,4m\})$. We have
\[
\Pf m\mathcal A^{4m}[I]=\frac12{\binom{2m}m}^2.
\]
\end{lemma}
\begin{proof}
First we write $\Omega_m \mathcal A^{4m}$ as
\begin{equation}
    \Omega_m \mathcal A^{4m}=\sum_\phi(-1)^{\#\inv(\phi)}\eta_1^{\phi(1)}\eta_2^{\phi(2)}\cdots \eta_{4m}^{\phi(4m)}
\end{equation}
where the sum is over the maps $\phi:\{1,\dots,4m\}\rightarrow \{1,2,3,4\}$ such that $\#\phi^{-1}(i)=m$ for each $i\in\{1,2,3,4\}$ and $\inv(\phi)=\{1\leq a<b\leq 4m:\phi(a)>\phi(b)\}$. Hence,
\begin{equation}
    \left(\Omega_m \mathcal A^{4m}\right)^2=\sum_{\phi,\phi'}(-1)^{\#\inv(\phi)+\#\inv(\phi')}\eta_1^{\phi(1)}\eta_2^{\phi(2)}\cdots \eta_{4m}^{\phi(4m)}\eta_1^{\phi'(1)}\eta_2^{\phi'(2)}\cdots \eta_{4m}^{\phi'(4m)}.
\end{equation}
Applying $\int_I$ to this polynomial, the surviving monomials $\eta_1^{\phi(1)}\eta_2^{\phi(2)}\cdots \eta_{4m}^{\phi(4m)}\eta_1^{\phi'(1)}\eta_2^{\phi'(2)}\cdots \eta_{4m}^{\phi'(4m)}$ are such that $\{\phi(a),\phi'(a)\}=\Itype I(a)$ for each $a\in\{1,\dots,4m\}$. Since $\Itype I(a)\in\{\{1,2\},\{3,4\}\}$, the value of $\phi'(a)$ is deduced from $\phi(a)$ by applying the involution $\tau =(1\ 2)(3\ 4)\in\S_4$. In other words,
\begin{equation}\label{eq_ABext1}
    \int_I\left(\Omega_m \mathcal A^{4m}\right)^2=\sum_{\phi}(-1)^{\#\inv(\phi)+\#\inv(\tau\circ\phi)}\int_I\eta_1^{\phi(1)}\eta_2^{\phi(2)}\cdots \eta_{4m}^{\phi(4m)}\eta_1^{\tau\circ\phi(1)}\eta_2^{\tau\circ\phi(2)}\cdots \eta_{4m}^{\tau\circ\phi(4m)}.
\end{equation}
Furthermore $\phi^{-1}(2)=\{1,\dots,2m\}\setminus \phi^{-1}(1)$ and $\phi^{-1}(4)=\{2m+1,\dots,4m\}\setminus \phi^{-1}(3)$. Hence, each $\phi$ in the right hand side of \eqref{eq_ABext1} can be associated to a pair $(L,R)\in\binom{\{1,\dots,2m\}}m\times\binom{\{2m+1,\dots,4m\}}m$. Conversely, any pair   $(L,R)\in\binom{\{1,\dots,2m\}}m\times\binom{\{2m+1,\dots,4m\}}m$ defines a unique map $\phi$. As a consequence, there are 
\begin{equation}\label{eq_nbterms}\binom{2m}m^2\end{equation} terms in the right hand side of \eqref{eq_ABext1}.\\
We have 
\begin{equation}
    \#\inv\phi=\#\{1\leq a<b\leq 2m:\phi(a)>\phi(b)\} + \#\{2m+1\leq a<b\leq 4m:\phi(a)>\phi(b)\},
\end{equation}
and
\begin{equation}
   \# \inv\tau\circ\phi=\#\{1\leq a<b\leq 2m:\tau\circ\phi(a)>\tau\circ\phi(b)\} + \#\{2m+1\leq a<b\leq 4m:\tau\circ\phi(a)>\tau\circ\phi(b)\}.
\end{equation}
Let $a,b\in \{1,\dots,2m\}$ with $\phi(a)\neq\phi(b)$, we have $\phi(a)>\phi(b)$ if and only if  $\tau\circ\phi(a)<\tau\circ\phi(b)$ and $\phi(a)<\phi(b)$ if and only if  $\tau\circ\phi(a)>\tau\circ\phi(b)$. So
\begin{equation}\begin{array}{l}
\#\{1\leq a<b\leq 2m:\phi(a)>\phi(b)\}+\#\{1\leq a<b\leq 2m:\tau\circ\phi(a)>\tau\circ\phi(b)\}=\\
\#\{1\leq a<b\leq 2m:\phi(a)>\phi(b)\}+\#\{1\leq a<b\leq 2m:\phi(a)<\phi(b)\}=\\
\#\{1\leq a<b\leq 2m:\phi(a)>\phi(b)\}+\#\{1\leq b<a\leq 2m:\phi(a)>\phi(b)\}=\\\#\{1\leq a,b\leq 2m:\phi(a)> \phi(b)\}=m^2,
\end{array}
\end{equation}
because $\#\phi^{-1}(1)=\#\phi^{-1}(2)=m$. In the same way, we obtain
\begin{equation}
\#\{2m+1\leq a<b\leq 4m:\phi(a)>\phi(b)\}+\#\{2m+1\leq a<b\leq 4m:\tau\circ\phi(a)>\tau\circ\phi(b)\}=m^2.
\end{equation}
Hence, $\#\inv(\phi)+\#\inv(\tau\phi)=2m^2$ and
\begin{equation}\label{eq_ABext2}
    \int_I\left(\Omega_m \mathcal A^{4m}\right)^2=\sum_{\phi}\int_I\eta_1^{\phi(1)}\eta_2^{\phi(2)}\cdots \eta_{4m}^{\phi(4m)}\eta_1^{\tau\circ\phi(1)}\eta_2^{\tau\circ\phi(2)}\cdots \eta_{4m}^{\tau\circ\phi(4m)}.
\end{equation}
Since each $\eta^{(i)}_a$ commutes with each $\eta^{(j)}_b$ when $i\neq j$, we obtain
\begin{equation}\label{eq_onemonomialext3}
\eta_1^{(\phi(1))}\cdots \eta_{4m}^{(\phi(4m))}\eta_1^{(\tau\circ\phi(1))}\cdots \eta_{4m}^{(\tau\circ\phi(4m))}=
\eta^{(1)}_{\phi^{-1}(1)}\eta^{(1)}_{\phi^{-1}(2)}\eta^{(2)}_{\phi^{-1}(2)}\eta^{(2)}_{\phi^{-1}(1)}\eta^{(3)}_{\phi^{-1}(3)}\eta^{(3)}_{\phi^{-1}(4)}
\eta^{(4)}_{\phi^{-1}(4)}\eta^{(4)}_{\phi^{-1}(3)},
\end{equation}
because $(\tau\circ\phi)^{-1}(1)=\phi^{-1}(2)$,  $(\tau\circ\phi)^{-1}(2)=\phi^{-1}(1)$, 
$(\tau\circ\phi)^{-1}(3)=\phi^{-1}(4)$, and $(\tau\circ\phi)^{-1}(4)=\phi^{-1}(3)$.
The sign obtained when applying $\int_I$ to \eqref{eq_onemonomialext3} is obtained by rearranging each  block $\eta^{(1)}_{\phi^{-1}(1)}\eta^{(1)}_{\phi^{-1}(2)}$, $\eta^{(2)}_{\phi^{-1}(2)}\eta^{(2)}_{\phi^{-1}(1)}$, $\eta^{(3)}_{\phi^{-1}(3)}\eta^{(3)}_{\phi^{-1}(4)}$, and $
\eta^{(4)}_{\phi^{-1}(4)}\eta^{(4)}_{\phi^{-1}(3)}$. But
\begin{equation}\label{eq_rord12}
    \eta^{(1)}_{\phi^{-1}(1)}\eta^{(1)}_{\phi^{-1}(2)}\eta^{(2)}_{\phi^{-1}(2)}\eta^{(2)}_{\phi^{-1}(1)}=(-1)^{m^2} \eta^{(1)}_{\phi^{-1}(1)}\eta^{(1)}_{\phi^{-1}(2)}\eta^{(2)}_{\phi^{-1}(1)}\eta^{(2)}_{\phi^{-1}(2)}=(-1)^{m^2}\eta^{(1)}_{\{1,\dots,2m\}}\eta^{(2)}_{\{1,\dots,2m\}}.
\end{equation}
Note that no sign appears between the second and third expressions, since the same rearrangement is applied to both groups of variables.
In the same way,
\begin{equation}\label{eq_rord34}
    \eta^{(3)}_{\phi^{-1}(3)}\eta^{(3)}_{\phi^{-1}(4)}\eta^{(4)}_{\phi^{-1}(4)}\eta^{(4)}_{\phi^{-1}(3)}=(-1)^{m^2}\eta^{(3)}_{\{2m+1,\dots,4m\}}\eta^{(4)}_{\{2m+1,\dots,4m\}}.
\end{equation}
From \eqref{eq_nbterms}, \eqref{eq_ABext2}, \eqref{eq_rord12}, and \eqref{eq_rord34}, we deduce that 
\begin{equation}
 \int_I\left(\Omega_m \mathcal A^{4m}\right)^2=\binom{2m}m^2.
\end{equation}
The result follows.
\end{proof}
From Proposition \ref{prop_Squaresk=4} and according to Remark \ref{rem_strpos}, Lemma \ref{lem_AABB} implies  the following special case of the generalized Alon--Tarsi conjecture \ref{conj_GAT}.
\begin{theorem}\label{theo_conjmeq4}
For any $m>0$, we have
\[\els(m,4)-\ols(m,4)>0\]
\end{theorem}
\begin{remark}\label{rem_countmatchovermatch}
    The reasoning used for $k=4$ cannot be easily generalized for any $k$ because it uses many times Equality \eqref{eq_match} and this property does not hold for $k>4$. For instance, for $k=6$, the $6$-tuple $(\{1,2,5\},\{1,3,5\},\{1,4,6\},\{2,3,5\},\{2,4,6\},\{3,4,6\})$ is balanced but $\match_I(\{3,5,6\})=\{4,6\}$ and $\match_I(\overline{\{3,5,6\}})=\match_I(\{1,2,4\})=\{5\}$. For this $6$-tuple, the corresponding term in \eqref{eq:ATLaplace} is nevertheless a square since $\Pf {(1)}\mathcal A^6[I]=8$, 
    $\Pf {(1)}\mathcal A^6[J]=-8$, and $(-1)^{\llrr I}=-1$.
\end{remark}
The proof of Proposition \ref{prop_Squaresk=4} uses $k=4$ only through \eqref{eq_match}. For $k=2\ell$, the
other steps hold. In particular, for $\ell$-subsets $T_a,T_b$ of
$\{1,\dots,2\ell\}$ one has $\#(\overline{T_a}\cap\overline{T_b})=\#(T_a\cap T_b)$,
so that $h_I=h_J$. The involution $\tau$ gives $h=0$ and the factor
$\varepsilon(\tau)^\ell=(-1)^{\ell m}$, and $(-1)^{\llbracket I\rrbracket}=(-1)^{\ell m}$.
This gives the following more general statement.

\begin{proposition}\label{prop_selfdual}
Let $k=2\ell$ and let $I$ be a balanced $k$-tuple such that
$\#\match_I(T)=\#\match_I(\overline T)$ for every $\ell$-subset $T$ of
$\{1,\dots,k\}$. Then
\[
(-1)^{\llbracket I\rrbracket}\Pf m(\mathcal A^{mk}[I])\,\Pf m(\mathcal A^{mk}[J])
=\Pf m(\mathcal A^{mk}[I])^2 .
\]
\end{proposition}

For $k=4$, every balanced $I$ satisfies the hypothesis. For $k\geq6$,
the positive duality property (Definition~\ref{ConjSquares}) concerns the balanced $I$ which do not satisfy
it.
\section{The combinatorics of the hyperpfaffian minors of  fundamental antisymmetric tensors\label{sec_combi}}
We recall that we consider only the cases where $mk$ is even.

\subsection{Matching classes}
The first step is to consider only balanced $I$, since, by Proposition \ref{prop-balanced}, all other cases yield a vanishing hyperpfaffian minor.\\
We say that a vector $\mathbf m=(\mathfrak m_T)_{T}\in\mathbb N^{\binom{\{1,\dots,k\}}{\ell}}$ is a \emph{distribution vector} if, for every $i\in\{1,\dots,k\}$, we have
$\displaystyle
\sum_{i\in T\in\binom{\{1,\dots,k\}}{\ell}}\mathfrak m_T=\ell m.
$ The map $\match$ defined by $\match(I)=(\#\match_I(T))_T$ is a surjection from the set of the balanced $k$-tuples onto the set of distribution vectors of $\mathbb N^{\binom{\{1,\dots,k\}}{\ell}}$. We endow $\binom {\{1,\dots,k\}}\ell$ with the relation defined by 
 $T<T'$ if and only if $\min T\triangle T'\in T$, where $T\triangle T':=\big((T\setminus T')\cup (T'\setminus T)\big)$ denotes the symmetric difference.  Notice that $<$ is a total order on $\binom{\{1,\dots,k\}}\ell$:
if $T\neq T'$ then $T\triangle T'\neq\emptyset$ and its minimum belongs to
exactly one of $T$, $T'$; moreover $T<T'$ if and only if the increasing word
of $T$ is lexicographically smaller than that of $T'$, hence $<$ is transitive.\\
 For any distribution vector $\mathbf m$, we define a balanced $k$-tuple $K_{\mathbf m}$ such that $\match(K_{\mathbf m})=\mathbf m$  as follows: We let $\binom{\{1,\dots, k\}}\ell=\{T^{(1)}<\cdots<T^{(\binom k\ell)}\}$. We set $N_{\mathbf m, \alpha}=\sum_{i=1}^\alpha\mathfrak m_{T^{(i)}}$, \begin{equation}K_{\mathbf m}^{(i)}=\bigcup_{\alpha: i\in T^{(\alpha)}}\{N_{ \mathbf m,\alpha-1}+1,\dots,N_{\mathbf m,\alpha}\},\end{equation} and $K_{\mathbf m}=(K_{\mathbf m}^{(1)},\dots,K_{\mathbf m}^{(k)})$. 
 By construction we have $\match(K_{\mathbf m})=\mathbf m$ and so $K_{\mathbf m}$ is balanced. Also we have
 \begin{equation}\label{eq_increasingItype}
     \Itype {K_{\mathbf m}}(a)< \Itype {K_{\mathbf m}}(b)\Rightarrow a<b
 \end{equation}
 Indeed, since $\mathbf m$ is a distribution vector,
\begin{equation}
\sum_{T}\mathfrak m_T=\frac1\ell\sum_{i=1}^k\sum_{T\ni i}\mathfrak m_T
=\frac1\ell\,k\,\ell m=mk ,
\end{equation}
so that the intervals
$B_\alpha=\{N_{\mathbf m,\alpha-1}+1,\dots,N_{\mathbf m,\alpha}\}$,
$1\le\alpha\le\binom k\ell$ (some of them possibly empty), form a set
partition of $\{1,\dots,mk\}$. For $a\in\{1,\dots,mk\}$, let $\alpha(a)$ be
the unique index such that $a\in B_{\alpha(a)}$. Since the $B_\alpha$ are
pairwise disjoint, $a\in K^{(i)}_{\mathbf m}$ if and only if
$i\in T^{(\alpha(a))}$; that is,
$
\Itype{K_{\mathbf m}}(a)=T^{(\alpha(a))}.$

Now, if $\Itype{K_{\mathbf m}}(a)<\Itype{K_{\mathbf m}}(b)$, then
$T^{(\alpha(a))}<T^{(\alpha(b))}$, hence $\alpha(a)<\alpha(b)$, and
$
a\le N_{\mathbf m,\alpha(a)}\le N_{\mathbf m,\alpha(b)-1}<b .
$
Equivalently, the map $a\mapsto\Itype{K_{\mathbf m}}(a)$ is weakly
increasing. This implies \eqref{eq_increasingItype}. In particular, for $a<b$ one has
\begin{equation}\label{eq_a<bItype} \Itype{K_{\mathbf m}}(a)\neq\Itype{K_{\mathbf m}}(b)
\Leftrightarrow \Itype{K_{\mathbf m}}(a)<\Itype{K_{\mathbf m}}(b).
\end{equation}
 \begin{example}
     For $m=1$, $k=4$ and $\ell=2$, we have
     \[
     \binom{\{1,2,3,4\}}2=\big\{\{1,2\}<\{1,3\}<\{1,4\}<\{2,3\}<\{2,4\}<\{3,4\}\}.
     \]
     The vector $\mathbf m=(\mathfrak m_T)_T$ with $\mathfrak m_{\{1,4\}}=\mathfrak m_{\{2,3\}}=2$ and $\mathfrak m_T=0$ if $T\neq \{1,4\},\{2,3\}$ is a distribution vector.\\
     We have $N_{\mathbf m,0}=N_{\mathbf m,1}=N_{\mathbf m,2}=0$, $N_{\mathbf m,3}=2$, 
     $N_{\mathbf m,4}=N_{\mathbf m,5}=N_{\mathbf m,6}=4$.\\
     Hence $K_{\mathbf m}=(\{1,2\},\{3,4\},\{3,4\},\{1,2\})$. \\
     We have $\Itype {K_{\mathbf m}}(1)=\Itype {K_{\mathbf m}}(2)=\{1,4\}$, $\Itype {K_{\mathbf m}}(3)=\Itype {K_{\mathbf m}}(4)=\{2,3\}$ and so $\match (K_{\mathbf m})=\mathbf m$. 
 \end{example}
The pre-image $\match^{-1}$ partitions the set of balanced $k$-tuples into classes called \emph{matching classes}. The size of the matching class associated to a distribution vector $\mathbf m$ is \begin{equation}\#\match^{-1}(\mathbf m)=\frac{(mk)!}{\prod_{T\in\binom{\{1,\dots,k\}}\ell}\mathfrak m_T!}.\end{equation}
\begin{example}
    There are $6$ distribution vectors for $m=1$, $k=4$ and $\ell=2$:
   \[\begin{array}{ccc}
\mathbf m_1=(2,0,0,0,0,2),&\mathbf m_2=(0,2,0,0,2,0),&\mathbf m_3=(0,0,2,2,0,0),\\
\mathbf m_4=(0,1,1,1,1,0),&\mathbf m_5=(1,0,1,1,0,1),&\mathbf m_6=(1,1,0,0,1,1).
   \end{array}
   \]
   There are $6=\binom42$ balanced $4$-tuples in the matching class associated to $\mathbf m_3$:
   \[
\begin{array}{ccc}
     (\{1,2\},\{3,4\},\{3,4\},\{1,2\}),&(\{1,3\},\{2,4\},\{2,4\},\{1,3\}),&(\{1,4\},\{2,3\},\{2,3\},\{1,4\}),\\
     (\{2,3\},\{1,4\},\{1,4\},\{2,3\}),&(\{2,4\},\{1,3\},\{1,3\},\{2,4\})&(\{3,4\},\{1,2\},\{1,2\},\{3,4\}).
\end{array}
   \]
\end{example}
For the sake of simplicity, if $I=(I^{(1)},\dots,I^{(k)})$ we denote $\overline I=(\overline {I^{(1)}},\dots,\overline{I^{(k)}})=(\{1,\dots,mk\}\setminus I^{(1)},\dots,\{1,\dots,mk\}\setminus I^{(k)})$. The types of $\overline I$ are the complement of the types of $I$. So $\match(\overline I)$ depends only on $\match(I)$.

The map $T\mapsto\overline{T}$ reverses the order $<$ on subsets
because $\min(\overline{T}\triangle\overline{T'})=\min(T\triangle T')$ lies in
$\overline{T}$ if and only if it does not lie in $T$.
Hence the types of the elements of $\overline{K_{\mathbf m}}$ are weakly
decreasing, whereas those of $K_{\mathtt{match}(\overline{K_{\mathbf m}})}$
are weakly increasing. So we have
\[
  \overline{K_{\mathbf m}}=\omega\cdot K_{\mathtt{match}(\overline{K_{\mathbf m}})},
\]
where $\omega\in\mathfrak S_{mk}$ reverses the order of the blocks of
elements having the same type. 
We apply Proposition~\ref{prop-renumer} with
$\ell'=k-\ell$ in place of $\ell$. The sign is $(-1)^{h}\varepsilon(\omega)^{\ell'}$. The pairs $a<b$ with $\omega(a)>\omega(b)$ are the pairs of elements with different types. Each pair of elements with the same type contributes $2\ell'$, an even number. So we may sum over all the pairs $a<b$. Denoting by $T_a$ the type of $a$, the exponent is congruent modulo $2$ to
\[
\sum_{a<b}\big(\#(T_a\cap T_b)+\ell'\big)=k\binom{\ell'm}2+\ell'\binom{mk}2\equiv\frac12m^2k\ell^2 ,
\]
because $mk$ is even. Hence
\begin{equation}\label{eq:Kbar-sign}
  \mathtt{PF}^{(m)}\mathcal A^{mk}\bigl[\overline{K_{\mathbf m}}\bigr]
  =(-1)^{\frac12 m^2k\ell^2}\,
   \mathtt{PF}^{(m)}\mathcal A^{mk}\bigl[K_{\mathtt{match}(\overline{K_{\mathbf m}})}\bigr].
\end{equation}
Furthermore, for any balanced 
$k$-tuple $I$, we have
\begin{equation}
    \sum_{i=1}^k\sum_{a\in I^{(i)}}a=\ell\sum_{a=1}^{mk}a=\ell\binom{mk+1}2.
\end{equation}
Hence,
\begin{equation}
    \llrr I=k\binom{\ell m+1}2+\ell\binom{mk+1}2=\frac12\ell mk(m\ell+mk+2)\equiv \frac12m^2k\ell^2\pmod 2,
\end{equation}
because $mk$ is even. Let $\sigma\in\S_{mk}$. By Proposition~\ref{prop-renumer},
\[
\Pf m\mathcal A^{mk}[\sigma\cdot I]\,\Pf m\mathcal A^{mk}[\sigma\cdot\overline I]
=(-1)^{h_I+h_{\overline I}}\varepsilon(\sigma)^{k}\,
\Pf m\mathcal A^{mk}[I]\,\Pf m\mathcal A^{mk}[\overline I].
\]
For each pair $a<b$ with $\sigma(a)>\sigma(b)$, we have
$\#\big(\overline{\Itype I(a)}\cap\overline{\Itype I(b)}\big)
=k-2\ell+\#\big(\Itype I(a)\cap\Itype I(b)\big)$. Hence
$h_I+h_{\overline I}\equiv k\,\#\inv(\sigma)\pmod 2$, and the sign is
$\varepsilon(\sigma)^{2k}=1$. So the product
$\Pf m\mathcal A^{mk}[I]\,\Pf m\mathcal A^{mk}[\overline I]$ depends only on
$\match(I)$.
 So we obtain
\begin{equation}\label{eq_matchclasspfaf}
    \Pf m\mathcal A^{mk}=\frac {1}{\binom k\ell}\sum_{\mathbf m}\frac{(mk)!}{\displaystyle\prod_{T\in\binom{\{1,\dots,mk\}}\ell}\frak m_T!}\Pf m\mathcal A^{mk}[K_{\mathbf m}]\Pf m\mathcal A^{mk}\Big[K_{\match(\overline{K_{\mathbf m}})}\Big],
\end{equation}
where the sum is over the distribution vectors $\mathbf m$.
\begin{example}
    For $m=1$, $k=4$ and $\ell=2$, we have only to compute $6$ terms corresponding to the $6$ matching classes:
    \[
        \begin{array}{|c|c|}
        \hline\mathbf m&K_{\mathbf m}\\\hline
             (2,0,0,0,0,2)&I_1=(\{1,2\},\{1,2\},\{3,4\},\{3,4\}) \\
             (0,2,0,0,2,0)&I_2=(\{1,2\},\{3,4\},\{1,2\},\{3,4\})\\
             (0,0,2,2,0,0)&I_3=(\{1,2\},\{3,4\},\{3,4\},\{1,2\})\\
             (0,1,1,1,1,0)&I_4=(\{1,2\},\{3,4\},\{1,3\},\{2,4\})\\
             (1,0,1,1,0,1)&I_5=(\{1,2\},\{1,3\},\{3,4\},\{2,4\})\\
             (1,1,0,0,1,1)&I_6=(\{1,2\},\{1,3\},\{2,4\},\{3,4\})\\\hline
        \end{array}
    \]
    We notice also that, in this case, we have $K_{\match(\overline{K_{\mathbf m}})}=K_{\mathbf m}$. According to \eqref{eq_matchclasspfaf} the computation of the hyperpfaffian reduces to
    \[\begin{array}{ll}
\big(\Pf 1\mathcal A^{4}[I_1]\big)^2+\big(\Pf 1\mathcal A^{4}[I_2]\big)^2+\big(\Pf 1\mathcal A^{4}[I_3]\big)^2\\ +4\Big(\big(\Pf 1\mathcal A^{4}[I_4]\big)^2+\big(\Pf 1\mathcal A^{4}[I_5]\big)^2+\big(\Pf 1\mathcal A^{4}[I_6]\big)^2\Big).\end{array}
    \]
    Notice that  $K_{\match(\overline{K_{\mathbf m}})}=K_{\mathbf m}$   is specific to the case $k=4$ (see Remark \ref{rem_countmatchovermatch}). It is not true in general. For instance, consider the case $m=1$, $k=6$ and $\ell=3$ and set $\mathfrak m_{\{1,2,3\}}=2$, $\mathfrak m_{\{1,4,5\}}=\mathfrak m_{\{2,4,6\}}=\mathfrak m_{\{3,5,6\}}=\mathfrak m_{\{4,5,6\}}=1$, and $\mathfrak m_{T}=0$ in the other cases.\\ We have $K_\mathbf m=(\{1,2,3\},\{1,2,4\}, \{1,2,5\},\{3,4,6\},\{3,5,6\},\{4,5,6\})$.\\
    And so $\overline{K_\mathbf m} =(\{4,5,6\},\{3,5,6\},$ $\{3,4,6\},\{1,2,5\}, \{1,2,4\},\{1,2,3\})$.\\ Setting $\mathbf m'=\match\big(\overline{K_\mathbf m}\big)$, we obtain $\mathfrak m'_{\{4,5,6\}}=2\neq\mathfrak m_{\{4,5,6\}}=1$. 
\end{example}
\begin{remark}
Another way to understand distribution vectors is to view them as a combinatorial representation of the orbits under the action of the group $\S_{mk}$. Indeed, for $\sigma\in\S_{mk}$, we have for each $a\in\{1,\dots,mk\}$, $\Itype {\sigma\cdot I}(\sigma(a))=\Itype I(a)$ and so for each $T\in\binom{\{1,\dots,k\}}\ell$, we have $\match_{\sigma\cdot I}(T)=\sigma\cdot\match_{I}(T)$. Hence $\match(\sigma\cdot I)=\match(I)$. Conversely, assume $\match(I)=\match(J)$, then for each $T\in\binom{\{1,\dots,k\}}\ell$ we have $\#\match_I(T)=\#\match_J(T)$. For each $T$, we choose a bijection $\sigma_T:\match_I(T)\rightarrow \match_J(T)$. Since  the sets of the subsets $\match_I(T)$ (resp. $\match_J(T)$) defines a partition of $\{1,\dots,mk\}$, we construct a permutation $\sigma\in\S_{mk}$ by setting $\sigma(a)=\sigma_T(a)$ if $a\in \match_I(T)$. Hence, $\Itype J(\sigma(a))=\Itype I(a)=\Itype {\sigma\cdot I}(\sigma(a))$. Since a balanced $k$-tuple $I$ is characterized by  its map $\Itype I$, we deduce that $J=\sigma\cdot I$.

In other words, the orbits of the balanced $k$-tuples under the action of the group $\S_{mk}$ are exactly the matching classes.
\end{remark}

\subsection{Orbits of matching classes}
 We consider also the right action of $\S_k$ on each vector $I$, defined by $I\cdot \rho=(I^{(\rho(1))},\dots,I^{(\rho(k))})$. For $\#I^{(1)}=\cdots=\#I^{(k)}=\ell m$, we obtain 
\begin{equation}
    \Pf m\mathcal A^{km}[I\cdot \rho]=\varepsilon(\rho)^{m\ell}\Pf m\mathcal A^{mk}[I].
\end{equation}
Since $\overline{I\cdot \rho}=\overline I\cdot\rho$, we have
\begin{equation}
    \Pf m\mathcal A^{km}[I\cdot \rho]\Pf m\mathcal A^{km}[\overline{I\cdot \rho}]=\Pf m\mathcal A^{mk}[I]\Pf m\mathcal A^{mk}[\overline I].
\end{equation}
This means that it is sufficient to compute only one  hyperpfaffian minor  per orbit under the right action of the group $\mathfrak S_k$. We  therefore investigate compatibility with the left action of $\mathfrak S_{mk}$.\\
Consider the action of $\mathfrak S_k$ on the distribution vectors defined by $\mathbf m^\rho=(\mathfrak m^\rho_T)_T$ with $\mathfrak m^\rho_T=\mathfrak m_{\rho\cdot T}$. Since $\#\match_{I\cdot\rho}(T)=\#\match_I(\rho\cdot T)$, we have
\begin{equation}
\match(I\cdot\rho)=(\match(I))^\rho.
\end{equation}
A distribution vector can be represented as an element of $\mathbb N^{\binom{k}{\ell}}$ by writing
$
\mathbf m \sim (\mathfrak m_{T^{(1)}},\dots,\mathfrak m_{T^{(\binom{k}{\ell})}}),
$
where
$
\binom{\{1,\dots,k\}}{\ell}
={T^{(1)}<T^{(2)}<\cdots<T^{(\binom{k}{\ell})}}.
$\\
The orbit $\Orb_{\S_k}(\mathbf m)$ of a distribution vector $\mathbf m$ under the action of $\mathfrak S_k$ consists of the vectors $\mathbf m^\rho$ with $\rho\in\S_k$.

A distribution vector $\mathbf m$ is said to be \emph{minimal} if it is lexicographically minimal, for its representation as an element of $\mathbb N^{\binom k\ell}$, in its orbit. So the computation reduces to a sum over the minimal distribution vectors.
\begin{theorem}\label{theo_minmatchclasspfaf}
	Let $mk$ be even and $1\leq\ell<  k$. Then
\begin{equation}\label{eq_minmatchclasspfaf}
       \Pf m\mathcal A^{mk}=\frac {1}{\binom k\ell}\sum_{\mathbf m}\frac{(mk)!}{\displaystyle\prod_{T\in\binom{\{1,\dots,k\}}\ell}\frak m_T!}\#\Orb_{\S_k}(\mathbf m)\Pf m\mathcal A^{mk}[K_{\mathbf m}]\Pf m\mathcal A^{mk}\Big[K_{\match(\overline{K_{\mathbf m}})}\Big]
\end{equation}
where the sum is over the minimal distribution vectors $\mathbf m$.
\end{theorem}
\begin{example}
    For $m=1$, $k=4$, and $\ell=2$, there are only $2$ $\S_k$-orbits on the set of the distribution vectors:
    \[
    \{(2,0,0,0,0,2), (0,2,0,0,2,0), (0,0,2,2,0,0)\}\mbox{ and }\{(0,1,1,1,1,0),(1,0,1,1,0,1), (1,1,0,0,1,1)\}.\]
    The minimal distribution vectors are $(0,0,2,2,0,0)$ and $(0,1,1,1,1,0)$. Hence, the computation reduces to
    \[
3\Big(\Pf 1\mathcal A^4[(\{1,2\},\{3,4\},\{3,4\},\{1,2\})]\Big)^2+12
\Big(\Pf 1\mathcal A^4[(\{1,2\},\{3,4\},\{1,3\},\{2,4\})]\Big)^2  
    \]
\end{example}
\subsection{Minors of minors}
A \emph{block} of a balanced $k$-tuple $I$ is a map $\beta:\{1,\dots,km\}\rightarrow \{1,\dots,k\}$ such that for each $a\in\{1,\dots,mk\}$ we have $\beta(a)\in\Itype I(a)$ and  for each $i\in\{1,\dots,k\}$ we have $\#\beta^{-1}(i)=m$. We denote by $\mathcal B(I)$ the set of the blocks of a $k$-tuple $I$. For any $\beta\in\mathcal B(I)$, we define the $k$-tuple $I\setminus\beta$ by $\big(I\setminus\beta\big)^{(i)}=I^{(i)}\setminus\beta^{-1}(i)$, for each $i\in\{1,\dots,k\}$. Obviously, $I\setminus\beta$ is balanced and $\Itype {I\setminus\beta}(a)=\Itype I(a)\setminus \{\beta(a)\}$. We define also $\inv(\beta)=\{a<b:\beta(a)>\beta(b)\}$. A \emph{crossing} of $\beta$ is a pair $(a,b)\in\{1,\dots,mk\}^2$ such that $a<b$, $\beta(b)\in\Itype I(a)$, and $\beta(a)\neq \beta(b)$. We denote by $\cross(\beta)$, the set of the crossings of the block $\beta$.
\begin{example}\label{ex_cross}
Suppose $k=3$, $m=2$ and $\ell=2$ and consider the $3$-tuple \[I=(\{1,2,3,4\},\{1,2,5,6\},\{3,4,5,6\}).\] 
There are a total of $10$ blocks for $I$, namely:
\[
\begin{array}{rcl}
\mathcal B(I)&=&\big\{(1,1,3,3,2,2),  (1,2,1,3,2,3), (1,2,1,3,3,2), (1,2,3,1,2,3),(1,2,3,1,3,2),\\
&&(2,1,1,3,2,3),  (2,1,1,3,3,2), (2,1,3,1,2,3), (2,1,3,1,3,2), (2,2,1,1,3,3)\big\}
\end{array}
\]
For instance, the map (here written as a vector) $\beta=(1,2,1,3,2,3)$ is a block because $\beta(1)=1\in\Itype I(1)=\{1,2\}$, 
$\beta(2)=2\in\Itype I(2)=\{1,2\}$, $\beta(3)=1\in\Itype I(3)=\{1,3\}$, $\beta(4)=3\in\Itype I(4)=\{1,3\}$, $\beta(5)=2\in\Itype I(5)=\{2,3\}$, $\beta(6)=3\in\{2,3\}$, $\beta^{-1}(1)=\{1,3\}$, $\beta^{-1}(2)=\{2,5\}$, and $\beta^{-1}(3)=\{4,6\}$.\\
We have $I\setminus \beta=(\{2,4\},\{1,6\},\{3,5\})$. We check that $\Itype {I\setminus\beta}(1)=\{2\}=\Itype I(1)\setminus \{1\}$,
$\Itype {I\setminus\beta}(2)=\{1\}=\Itype I(2)\setminus \{2\}$,
$\Itype {I\setminus\beta}(3)=\{3\}=\Itype I(3)\setminus \{1\}$, 
$\Itype {I\setminus\beta}(4)=\{1\}=\Itype I(4)\setminus \{3\}$,
$\Itype {I\setminus\beta}(5)=\{3\}=\Itype I(5)\setminus \{2\}$, and
$\Itype {I\setminus\beta}(6)=\{2\}=\Itype I(6)\setminus \{3\}$.
We have also $\inv(\beta)=\{(2,3), (4,5)\}$ and
$\cross(\beta)=\{(1,2),(1,5),(2,3), (3,4), (3,6), (5,6)\}$.
\end{example}
Let $I$ be a balanced $k$-tuple with $\#I^{(i)}=\ell m$  for each $1\leq i\leq k$, for some $1\leq\ell <k$. From Corollary \ref{cor:firstblock}, we have
\begin{equation}\label{eq_bf1}
    \Pf m\mathcal A^{mk}[I]=\sum (-1)^{\llrr K}\left(\mathcal A^{mk}[I]\right)_{K^{(1)}\cdots K^{(k)}}\Pf m\mathcal A^{mk}[I][\overline K].
\end{equation}
where the sum is over the $k$-tuples $(K^{(1)},\dots,K^{(k)})$ of subsets of $\{1,\dots,\ell m\}$ of cardinality $m$ with $1\in K^{(1)}$ and $\llrr K=k\binom{m+1}2+\sum_{i=1}^k\sum_{a\in K^{(i)}}a.$\\
For each $s\in\{1,\dots,k\}$, we denote by $\varphi_s$ the unique increasing bijection $I^{(s)}\rightarrow \{1,\dots,\ell m\}$. For any $K$ as in the sum of \eqref{eq_bf1} we set $\widehat K^{(s)}=\varphi^{-1}_s(K^{(s)})\subset I^{(s)}$. Since $\varphi_1$ is increasing, the condition $1\in K^{(1)}$ is equivalent to $\min I^{(1)}\in \widehat K^{(1)}$. With this notation, we have
\begin{equation}\label{eq_bf1hyp}
\left(\mathcal A^{mk}[I]\right)_{K^{(1)}\cdots K^{(k)}}=
\left(\mathcal A^{mk}\right)_{\widehat K^{(1)}\cdots \widehat K^{(k)}}
\end{equation}
If the $\widehat K^{(s)}$ are not pairwise disjoint, then the entries in the right hand side of \eqref{eq_bf1hyp} vanish.
So  we can define $\beta_K:\{1,\dots,mk\}\rightarrow \{1,\dots,k\}$ by setting  $\beta_K(a)=i$ if $a\in \widehat K^{(i)}$ and we have \begin{equation}\left(\mathcal A^{mk}\right)_{\widehat K^{(1)}\dots \widehat K^{(k)}}=\left(\mathcal A^{mk}\right)_{\beta^{-1}_K(1)\dots \beta^{-1}_K(k)}=(-1)^{\#\inv(\beta_K)}.\end{equation} Furthermore 
\begin{equation}
    \Pf m\mathcal A^{mk}[I][\overline K]=\Pf m\mathcal A^{mk}[J]
\end{equation}
where $J=(I^{(1)}\setminus \widehat K^{(1)},\dots,I^{(k)}\setminus \widehat K^{(k)})=(I^{(1)}\setminus \beta_K^{-1}(1),\dots,I^{(k)}\setminus \beta_K^{-1}(k))=I\setminus\beta_K$.\\
We also have
\begin{equation}\begin{array}{rcl}
\llrr K&=&\displaystyle k\binom {m+1}2+\sum_{i=1}^k\sum_{a\in K^{(i)}}a\\
&=&\displaystyle k\binom {m+1}2+\sum_{i=1}^k\sum_{a\in K^{(i)}}\#\{b\in\{1,\dots,\ell m\}:b\leq a\}\\
&=&\displaystyle k\binom {m+1}2+\sum_{i=1}^k\sum_{a\in K^{(i)}}\left(\#\{b\in K^{(i)}:b\leq a\}+\#\{b\not\in K^{(i)}:b< a\}\right)\\
\end{array}
\end{equation}
But if $K^{(i)}=\{b_1<\cdots<b_m\}$ we have $\#\{b\in K^{(i)}:b\leq b_r\}=r$ for each $1\leq r\leq m$ and so $\sum_{a\in K^{(i)}}\#\{b\in K^{(i)}:b\leq a\}=\binom{m+1}2$. We deduce that
\begin{equation}
    \llrr K\equiv \sum_{i=1}^{k}\sum_{a\in K^{(i)}}\#\{b\not\in K^{(i)}:b< a\}\pmod 2.
\end{equation}
Since each $\varphi_s$ is increasing we obtain
\begin{equation}\begin{array}{rcl}
\displaystyle\sum_{i=1}^k\sum_{a\in K^{(i)}}\#\{b\not\in K^{(i)}:b< a\}&=&\displaystyle\sum_{i=1}^k \#\big\{(a,b)\in K^{(i)}\times\left( \{1,\dots,\ell m\}\setminus K^{(i)}\right):b<a\Big\}\\
&=&\displaystyle\sum_{i=1}^k\#\big\{(a,b)\in \widehat K^{(i)}\times \left(I^{(i)}\setminus \widehat K^{(i)}\right):b<a\Big\}\\
&=&\displaystyle\sum_{i=1}^k\#\big\{(a,b)\in \beta_K^{-1}(i)\times\left( I^{(i)}\setminus \beta_K^{-1}(i)\right):b<a\Big\}\\
\end{array}
\end{equation}
Exchanging the names of $a$ and $b$, the last set becomes $\cross(\beta_K)$. Hence
\begin{equation}
\llrr K\equiv\#\cross(\beta_K)\pmod 2,
\end{equation}
and \eqref{eq_bf1} becomes
\begin{equation}\label{eq_bf2}
    \Pf m\mathcal A^{mk}[I]=\sum (-1)^{\#\inv(\beta)+\#\cross(\beta)}\Pf m\mathcal A^{mk}[I\setminus\beta],
\end{equation}
where the sum is over the blocks $\beta$ of $I$ such that $\beta(\min I^{(1)})=1$.
\begin{example}
    Set $k=3, m=2$, and $\ell=2$. We want to compute $\Pf 2\mathcal A^{6}[I]$ for $I=(\{1,2,3,4\},\{1,2,5,6\},\{3,4,5,6\})$. According to Example \ref{ex_cross} and Formula \eqref{eq_bf2}, we have to compute $5$ minors indexed by the following blocks
    \[
    \begin{array}{|c|c|c|}
    \hline
         \beta&I_\beta &I\setminus\beta \\
         \hline\beta_1=(1,1,3,3,2,2)
         &(\{1,2\},\{5,6\},\{3,4\})&J_1=(\{3,4\},\{1,2\},\{5,6\})\\
         \beta_2=(1,2,1,3,2,3)&(\{1,3\},\{2,5\},\{4,6\})&J_2=(\{2,4\},\{1,6\},\{3,5\})\\
         \beta_3=(1,2,1,3,3,2)&(\{1,3\},\{2,6\},\{4,5\})&J_3=(\{2,4\},\{1,5\},\{3,6\})\\
         \beta_4=(1,2,3,1,2,3)&(\{1,4\},\{2,5\},\{3,6\})&J_4=(\{2,3\},\{1,6\},\{4,5\})\\
         \beta_5=(1,2,3,1,3,2)&(\{1,4\},\{2,6\},\{3,5\})&J_5=(\{2,3\},\{1,5\},\{4,6\})\\\hline
    \end{array}
    \]
For these blocks, one has
       \[
    \begin{array}{|c|c|c|}
    \hline
         \beta&\inv(\beta)&\cross(\beta)  \\\hline
         \beta_1
         & \{(3,5),(3,6),(4,5),(4,6))&\{(1,5),(1,6),(2,5),(2,6)\}\\
         \beta_2&\{(2,3),(4,5)\}&\{(1,2),(1,5),(2,3),(3,4),(3,6),(5,6)\}\\
         \beta_3&\{(2,3),(4,6),(5,6)\}&\{(1,2),(2,3),(3,4),(3,5),(1,6),(5,6)\}\\
         \beta_4&\{(2,4),(3,4),(3,5)\}&\{(1,2),(2,4),(3,4),(1,5),(4,6),(5,6)\}\\
         \beta_5&\{(2,4),(3,4),(3,6),(5,6)\}&\{(1,2),(2,4),(3,4),(4,5),(1,6),(5,6)\}\\\hline
    \end{array}
    \]
    Hence,
    \[
    \Pf 2\mathcal A^{6}[I]=\Pf 2\mathcal A^{6}[J_1]+\Pf 2\mathcal A^{6}[J_2]-\Pf 2\mathcal A^{6}[J_3]-\Pf 2\mathcal A^{6}[J_4]+\Pf 2\mathcal A^{6}[J_5].
    \]
\end{example}
The previous computation amounts to a re-encoding of the grouping of terms according to the orbits of $\mathfrak S_k$ (this grouping was already carried out in Corollary \ref{cor:firstblock}). We now turn to the grouping according to the orbits of $\mathfrak S_{mk}$.
\subsection{Assignment arrays}
Let $I=(I^{(1)}\dots,I^{(k)})$ be a $k$-tuple with $\#I^{(i)}=\ell m$. An $I$-\emph{assignment array}  is a family $\mathrm{Ar}=(\mathfrak{ar}_{T,i})_{T,i}$, doubly indexed  by the $I$-types $T$ and the integers $i\in\{1,\dots,k\}$, such that
\begin{itemize}
    \item $\mathfrak{ar}_{T,s}\in\mathbb N$ and $\mathfrak{ar}_{T,s}=0$ if $s\not\in T$,
    \item $\displaystyle\sum_{i=1}^k\mathfrak{ar}_{T,i}=\#\match_I(T)$ for each $T\in\binom{\{1,\dots,k\}}\ell$,
    \item $\displaystyle\sum_T\mathfrak {ar}_{T,i}=m$ for each $i\in\{1,\dots,k\}$.
\end{itemize}
We denote by $\mathcal{AR}(I)$ the set of the $I$-assignment arrays.

To each block $\beta\in\mathcal B(I)$, we associate an $I$-assignment array $\mathrm{ar}(\beta)=(\mathrm{ar}_{T,i}(\beta))_{T,i}$ defined by $\mathrm{ar}_{T,i}(\beta)=\#\{a\in\match_I(T):\beta(a)=i\}=\#(\match_I(T)\cap\beta^{-1}(i))$.
    
\begin{example}\label{ex_ar}
    Consider $I=(\{1,2,3,4\},\{1,2,5,6\},\{3,4,5,6\})$ for $k=3$ and $m=2$. There are $3$ $I$-assignment arrays :
    \[
\mathfrak{ar}_1=\begin{array}{|c|ccc|}\hline
&1&2&3\\
\hline
\{1,2\}&0&2&0\\
\{1,3\}&2&0&0\\
\{2,3\}&0&0&2\\\hline
    \end{array}
,     
\mathfrak{ar}_2=\begin{array}{|c|ccc|}\hline
&1&2&3\\
\hline
\{1,2\}&2&0&0\\
\{1,3\}&0&0&2\\
\{2,3\}&0&2&0\\\hline
    \end{array}
    \mbox{ and }
    \mathfrak{ar}_3=\begin{array}{|c|ccc|}
\hline&1&2&3\\
\hline
\{1,2\}&1&1&0\\
\{1,3\}&1&0&1\\
\{2,3\}&0&1&1\\\hline
    \end{array}.
    \]
We have $\match_I(\{1,2\})=\{1,2\}$, $\match_I(\{1,3\})=\{3,4\}$, and $\match_I(\{2,3\})=\{5,6\}$. Hence,
  \[
    \begin{array}{|c|c|}
    \hline
         \beta&\mathrm{ar}(\beta) \\
         \hline\beta_1=(1,1,3,3,2,2)
         &\mathfrak{ar}_2\\
         \beta_2=(1,2,1,3,2,3)&\mathfrak{ar}_3\\
         \beta_3=(1,2,1,3,3,2)&\mathfrak{ar}_3\\
         \beta_4=(1,2,3,1,2,3)&\mathfrak{ar}_3\\
         \beta_5=(1,2,3,1,3,2)&\mathfrak{ar}_3\\
         \beta_6=(2,1,1,3,2,3)&\mathfrak{ar}_3\\
         \beta_7=(2,1,1,3,3,2)&\mathfrak{ar}_3\\
         \beta_8=(2,1,3,1,2,3)&\mathfrak{ar}_3\\
         \beta_9=(2,1,3,1,3,2)&\mathfrak{ar}_3\\
         \beta_{10}=(2,2,1,1,3,3)&\mathfrak{ar}_1\\\hline
    \end{array}
    \]
\end{example}

Following \eqref{eq_minmatchclasspfaf}, we assume $I=K_{\mathbf m}$ for some distribution vector $\mathbf m$. Let $\beta\in\mathcal B(I)$, we define $\sigma_\beta\in\S_{mk}$ by setting
\begin{equation}\label{eq_sigmabeta}\begin{array}{rcl}
\sigma_\beta(a)&=&\#\{b\in\{1,\dots,mk\}:\Itype {I\setminus\beta}(b)<\Itype {I\setminus\beta}(a)\}\\
&&+\#\{b\in\{1,\dots,mk\}:b\leq a, \Itype {I\setminus\beta}(b)=\Itype {I\setminus\beta}(a)\}.
\end{array}\end{equation}
We have 
\begin{equation}\sigma_\beta\cdot (I\setminus\beta)=K_{\match(I\setminus\beta)},\end{equation}
and, from Proposition \ref{prop-renumer},
\begin{equation}\label{eq_I2K}
\Pf m\mathcal A^{mk}[I\setminus\beta]=(-1)^{h'}\Pf m\mathcal A^{mk}[K_{\match(I\setminus\beta)}]
\end{equation}
with
\begin{equation}
\begin{array}{rcl}
h'&=&\displaystyle(\ell-1)\#\inv(\sigma_\beta)+\sum_{a<b, \sigma_\beta(a)>\sigma_\beta(b)}\#(\Itype{I\setminus\beta}(a)\cap \Itype{I\setminus\beta}(b))\\
&\equiv&\displaystyle\sum_{a<b, \sigma_\beta(a)>\sigma_\beta(b)}(\ell-1-\#(\Itype{I\setminus\beta}(a)\cap \Itype{I\setminus\beta}(b)))\pmod 2\\
&\equiv&\displaystyle\sum_{a<b, \sigma_\beta(a)>\sigma_\beta(b)}\#(\Itype{I\setminus\beta}(a)\setminus \Itype{I\setminus\beta}(b))\pmod 2.
\end{array}
\end{equation}
The last equality comes from the fact that $\Itype{I\setminus\beta}(a)=(\Itype{I\setminus\beta}(a)\cap \Itype{I\setminus\beta}(b))\uplus (\Itype{I\setminus\beta}(a)\setminus \Itype{I\setminus\beta}(b))$ and $\#\Itype{I\setminus\beta}(a)=\ell-1$ because $I\setminus\beta$ is balanced.

Notice that  since $\Itype{I\setminus\beta}(a)=\Itype I(a)\setminus\{\beta(a)\}$ and
$\beta(a)\in\Itype I(a)$, we have $\Itype{I\setminus\beta}(a)=T$ if and only
if $\beta(a)=i\notin T$ and $\Itype I(a)=T\cup\{i\}$ for some $i$. Hence
\begin{equation}
\match_{I\setminus\beta}(T)=\biguplus_{i\notin T}
\big(\match_I(T\cup\{i\})\cap\beta^{-1}(i)\big)\mbox{ and }\#\match_{I\setminus\beta}(T)=\sum_{i\notin T}\mathrm{ar}_{T\cup\{i\},i}(\beta).
\end{equation}
It follows that the $k$-tuple $K_{\match(I\setminus\beta)}$ in the right hand side of \eqref{eq_I2K} depends only on $\mathrm{ar}(\beta)$. If $\mathbf{ar}=\mathrm{ar}(\beta)$, we denote $K_{\mathbf m,\mathbf{ar}}:=K_{\match(I\setminus\beta)}$.

Set  
\begin{equation}\cost(\beta)=\{(a,b,i):a<b, i\in\Itype {I\setminus\beta}(a)\setminus \Itype {I\setminus\beta}(b), \Itype {I\setminus\beta}(a)>\Itype {I\setminus\beta}(b)\}.\end{equation}
From \eqref{eq_sigmabeta}, $\sigma_\beta(a)>\sigma_\beta(b)$ if and only if $\Itype {I\setminus\beta}(a)> \Itype {I\setminus\beta}(b)$ or ($\Itype {I\setminus\beta}(a)= \Itype {I\setminus\beta}(b)$ and $a>b$). Hence
\begin{equation}
\cost(\beta)=\{(a,b,i):a<b, i\in\Itype {I\setminus\beta}(a)\setminus \Itype {I\setminus\beta}(b), \sigma_\beta(a)>\sigma_\beta(b)\},
\end{equation}
and then $h'\equiv\#\cost(\beta)\pmod 2$.\\
We define $\mathcal P_{<}=\{(a,b)\in\{1,\dots,mk\}^2:a<b\}$, $\mathcal P_<^{=}=\{(a,b)\in\mathcal P_{<}:\Itype I(a)=\Itype I(b)\}$ and $\mathcal P_<^{\neq}=\{(a,b)\in\mathcal P_{<}:\Itype I(a)\neq\Itype I(b)\}$. Also we set $\inv^{*}(\beta)=\inv(\beta)\cap \mathcal P_<^{*}$, $\cross^{*}(\beta)=\cross(\beta)\cap \mathcal P_<^{*}$, and $\cost^{*}(\beta)=\cost(\beta)\cap \mathcal P_<^{*}$ for $*\in\{=,\neq\}$.

We need the two following lemmas.
\begin{lemma} Let $\beta\in\mathcal B(K_{\mathbf m})$  for some distribution vector $\mathbf m$.
    The quantities $\#\inv^{\neq }(\beta)$, $\#\cross^{\neq}(\beta)$, and $\#\cost^{\neq }(\beta)$ depend only on $\mathrm{ar}(\beta)$.
\end{lemma}
\begin{proof}
Set $I=K_{\mathbf m}$. For $T\in\binom{\{1,\dots,k\}}\ell$ and
$i\in\{1,\dots,k\}$, we let
$
C_{T,i}=\match_I(T)\cap\beta^{-1}(i)$. So we have $
\#C_{T,i}=\mathrm{ar}_{T,i}$ and $\{1,\dots,mk\}=\biguplus_{T,i}C_{T,i}$.
From \eqref{eq_a<bItype}, 
\begin{equation}\label{eq_Pneqdecomp}
\mathcal P_<^{\neq}
=\biguplus_{T<T'}\ \biguplus_{i,j\in\{1,\dots,k\}} C_{T,i}\times C_{T',j}.
\end{equation}
Consequently, for any function $w$ defined on the quadruples
$(T,T',i,j)$ with values in $\mathbb N$, we have
\begin{equation}\label{eq_weightsum}
\sum_{(a,b)\in\mathcal P_<^{\neq}}
w\big(\Itype I(a),\Itype I(b),\beta(a),\beta(b)\big)
=\sum_{T<T'}\ \sum_{i,j=1}^k w(T,T',i,j)\,
\mathrm{ar}_{T,i}(\beta)\,\mathrm{ar}_{T',j}(\beta),
\end{equation}
which depends only on $\mathrm{ar}(\beta)$. It remains to check that each
of the three quantities is of the form \eqref{eq_weightsum}.
We define the three following mappings
\begin{itemize}
    \item $w_{inv}(T,T',i,j)=1$ if $i>j$ and $0$ otherwise.
    \item $w_{cross}(T,T',i,j)=1$ if $j\in T$ and $i\neq j$,
and $0$ otherwise.
\item $w_{cost}(T,T',i,j)=\#(T\setminus\{i\})\setminus (T'\setminus\{j\})$ if $T\setminus\{i\}>T'\setminus\{j\}$ and $0$ otherwise.
\end{itemize}
A pair $(a,b)\in\mathcal P_<^{\neq}$ belongs to
$\inv^{\neq}(\beta)$ if and only if $\beta(a)>\beta(b)$. So by \eqref{eq_weightsum}, we obtain
\begin{equation}\label{eq_indinv}
\#\inv^{\neq}(\beta)=\sum_{(a,b)\in\mathcal P_<^{\neq}}w_{inv}(\Itype I(a),\Itype I(b),\beta(a),\beta(b))=\sum_{T<T'}\ \sum_{i>j}
\mathrm{ar}_{T,i}(\beta)\,\mathrm{ar}_{T',j}(\beta).
\end{equation}

A pair $(a,b)\in\mathcal P_<^{\neq}$ belongs to
$\cross^{\neq}(\beta)$ if and only if $\beta(b)\in\Itype I(a)$ and
$\beta(a)\neq\beta(b)$. So by \eqref{eq_weightsum}, we obtain
\begin{equation}\label{eq_indcross}
\#\cross^{\neq}(\beta)=\sum_{(a,b)\in\mathcal P_<^{\neq}}w_{cross}(\Itype I(a),\Itype I(b),\beta(a),\beta(b))=\sum_{T<T'}\ \sum_{\substack{j\in T\\ i\neq j}}
\mathrm{ar}_{T,i}(\beta)\,\mathrm{ar}_{T',j}(\beta).
\end{equation}
Since $\Itype{I\setminus\beta}(a)=\Itype I(a)\setminus\{\beta(a)\}$,
the number of triples $(a,b,i)\in\cost(\beta)$ with a given
$(a,b)\in\mathcal P_<^{\neq}$ is $\#(\Itype I(a)\setminus\{\beta(a)\})\setminus 
(\Itype I(b)\setminus\{\beta(b)\})$ if $\Itype I(a)\setminus\{\beta(a)\}>\Itype I(b)\setminus\{\beta(b)\}$ and $0$ otherwise.
So by \eqref{eq_weightsum}, we obtain
\begin{equation}\label{eq_indcost}
\#\cost^{\neq}(\beta)=\sum_{T<T'}\ \sum_{i\in T,\,j\in T'}
w_{cost}\big(T,T',i,j\big)\,
\mathrm{ar}_{T,i}(\beta)\,\mathrm{ar}_{T',j}(\beta).
\end{equation}
In the three cases the right-hand side depends only on $\mathrm{ar}(\beta)$,
which proves the lemma.
\end{proof}

\begin{lemma}\label{lem_parity_eq}
Let $I$ be a balanced $k$-tuple and $\beta\in\mathcal B(I)$. Then
\[
\#\inv^{=}(\beta)+\#\cost^{=}(\beta)=\#\cross^{=}(\beta).
\]
In particular
$\#\inv^{=}(\beta)+\#\cross^{=}(\beta)+\#\cost^{=}(\beta)
=2\,\#\cross^{=}(\beta)\equiv0\pmod 2$.
\end{lemma}

\begin{proof}
Let $(a,b)\in\mathcal P_<^{=}$, set $T=\Itype I(a)=\Itype I(b)$,
$i=\beta(a)$ and $j=\beta(b)$. Since $\beta$ is a block, $i,j\in T$.
Since $j\in T=\Itype I(a)$, the pair $(a,b)$ is a crossing
of $\beta$ if and only if $i\neq j$. Hence
\[
\cross^{=}(\beta)=\{(a,b)\in\mathcal P_<^{=}:\beta(a)\neq\beta(b)\}
=\inv^{=}(\beta)\uplus\{(a,b)\in\mathcal P_<^{=}:\beta(a)<\beta(b)\}.
\]
Furthermore, we have $\Itype{I\setminus\beta}(a)=T\setminus\{i\}$ and
$\Itype{I\setminus\beta}(b)=T\setminus\{j\}$.
If $i=j$ these two sets are equal, so no triple $(a,b,i')$ belongs to
$\cost(\beta)$. If $i\neq j$, then
\[
(T\setminus\{i\})\setminus(T\setminus\{j\})=\{j\}
\quad\text{and}\quad
(T\setminus\{i\})\,\triangle\,(T\setminus\{j\})=\{i,j\}.
\]
By definition of the order, $T\setminus\{i\}>T\setminus\{j\}$ if and only if
$\min(i,j)\in T\setminus\{j\}$, that is, if and only if $i<j$. Hence the only
possible triple is $(a,b,\beta(b))$, and it belongs to $\cost(\beta)$ if and only if
$\beta(a)<\beta(b)$. The map $(a,b,\beta(b))\mapsto(a,b)$ is therefore a bijection
$$
\cost^{=}(\beta)\longrightarrow
\{(a,b)\in\mathcal P_<^{=}:\beta(a)<\beta(b)\}.
$$
Combining with the decomposition of $\cross^{=}(\beta)$ gives
$\#\inv^{=}(\beta)+\#\cost^{=}(\beta)=\#\cross^{=}(\beta)$.
\end{proof}
Combining these two lemmas with \eqref{eq_bf2} and \eqref{eq_I2K}, one obtains
\begin{equation}
    \Pf m\mathcal A^{mk}[K_{\mathbf m}]=\sum (-1)^{\theta(\mathbf {ar})}\mathbf N(\mathbf {ar})\Pf m\mathcal A^{mk}[K_{\mathbf m,\mathbf {ar}}],
\end{equation}
where the sum is over the $K_{\mathbf m}$-assignment arrays $\mathbf{ar}=(\mathfrak{ar}_{T,i})$ such that $\mathfrak{ar}_{\Itype {K_{\mathbf m}}(1),1}>0$,  $\theta(\mathbf{ar})=\#\inv^{\neq}(\beta)+\#\cross^{\neq}(\beta)+\#\cost^{\neq}(\beta)$ for any $\beta\in\mathrm{ar}^{-1}(\mathbf{ar})$, and $\mathbf N(\mathbf{ar})=\#\{\beta\in\mathcal B(I):\mathrm{ar}(\beta)=\mathbf{ar}, \beta(1)=1\}$.

If $I$ is a balanced $k$-tuple,
since the sets $\match_I(T)$ partition $\{1,\dots,mk\}$, a map
$\beta:\{1,\dots,mk\}\to\{1,\dots,k\}$ is determined by its restrictions
$\beta_T$ to the sets $\match_I(T)$, which can be chosen independently.
The condition $\mathrm{ar}(\beta)=\mathbf{ar}$ means that, for each $T$,
$\beta_T$ takes the value $i$ exactly $\mathfrak{ar}_{T,i}$ times; there are
$(\#\match_I(T))!/\prod_i\mathfrak{ar}_{T,i}!$ such maps $\beta_T$.
Any such $\beta$ is a block: $\beta(a)\in\Itype I(a)$ because
$\mathfrak{ar}_{T,i}=0$ for $i\notin T$, and
$\#\beta^{-1}(i)=\sum_T\mathfrak{ar}_{T,i}=m$.
This gives
\begin{equation}
    \#\{\beta\in\mathcal B(I):\mathrm{ar}(\beta)=\mathbf{ar}\}
=\prod_{T}\frac{(\#\match_I(T))!}{\prod_{i=1}^k\mathfrak{ar}_{T,i}!}.
\end{equation}
 When $I=K_{\mathbf m}$, if we restrict the computation to the $\beta$'s satisfying $\beta(\min I^{(1)}=1$, the only change is
that $\beta(\min K_{\mathbf m}^{(1)})=1$ 
leaves $\frac{(\mathfrak m_{\Itype {K_{\mathbf m}}(1)}-1)!}{\big((\mathfrak{ar}_{\Itype {K_{\mathbf m}}(1),1}-1)!
\prod_{i\neq1}\mathfrak{ar}_{\Itype {K_{\mathbf m}}(1),i}!\big)}$ choices for $\beta_{\Itype {K_{\mathbf m}}(1)}$
(and none if $\mathfrak{ar}_{\Itype {K_{\mathbf m}}(1),1}=0$).

So we deduce
\begin{theorem}\label{theo_pfKm}
    Let $mk$ be even and $\mathbf m$ be a distribution vector. Then
    \[
     \Pf m\mathcal A^{mk}[K_{\mathbf m}]=\sum (-1)^{\theta(\mathbf {ar})}
     \frac{\mathfrak{ar}_{\Itype {K_{\mathbf m}}(1),1}}{\mathfrak m_{\Itype {K_{\mathbf m}}(1)}}
\prod_{T}\frac{\mathfrak m_T!}{\prod_i\mathfrak{ar}_{T,i}!}
\Pf m\mathcal A^{mk}[K_{\mathbf m,\mathbf {ar}}]
    \]
    where the sum is over the $K_{\mathbf m}$-assignment arrays $\mathbf{ar}=(\mathfrak{ar}_{T,i})$ such that $\mathfrak{ar}_{\Itype {K_{\mathbf m}}(1),1}>0$
\end{theorem}
\begin{example}
    Let $I= (\{1, 2, 3, 4\}, \{1, 2, 5, 6\}, \{3, 4, 5, 6\})=K_{\mathbf m}$. With $\mathfrak m_{\{1,2\}}=\mathfrak m_{\{1,3\}}\mathfrak m_{\{2,3\}}=2$. 
    In the assignment arrays listed in  Example \ref{ex_ar}, we only select those satisfying the constraint \(\mathfrak{ar}_{\{1,2\},1}>0\), that is: $\mathbf{ar}_2$ and $\mathbf{ar}_3$.
    We compute the sign associated to each of these arrays
    \[
    \begin{array}{|c|c|c|c|c|}
    \hline &\#\inv^{\neq}&\#\cross^{\neq}&\#\cost^{\neq}&(-1)^\theta\\\hline
    \mathbf{ar}_2&4&4&4&1\\
    \mathbf{ar}_3&2&3&2&-1\\\hline
    \end{array}
    \]
    Let us detail the computations. One has
    \[\begin{array}{rcl}
    \#\inv^{\neq}(\mathbf {ar})&=&\mathfrak{ar}_{\{1,2\},2}\mathfrak{ar}_{\{1,3\},1}+
    \mathfrak{ar}_{\{1,2\},3}\mathfrak{ar}_{\{1,3\},1}+\mathfrak{ar}_{\{1,2\},3}\mathfrak{ar}_{\{1,3\},2}+\\
&&\mathfrak{ar}_{\{1,2\},2}\mathfrak{ar}_{\{2,3\},1}+
    \mathfrak{ar}_{\{1,2\},3}\mathfrak{ar}_{\{2,3\},1}+\mathfrak{ar}_{\{1,2\},3}\mathfrak{ar}_{\{2,3\},2}+\\
    &&\mathfrak{ar}_{\{1,3\},2}\mathfrak{ar}_{\{2,3\},1}+
    \mathfrak{ar}_{\{1,3\},3}\mathfrak{ar}_{\{2,3\},1}+\mathfrak{ar}_{\{1,3\},3}\mathfrak{ar}_{\{2,3\},2}.
    \end{array},
    \]
    \[
\begin{array}{rcl}
    \#\cross^{\neq}(\mathbf{ar})&=&
    \mathfrak{ar}_{\{1,2\},1}\mathfrak{ar}_{\{2,3\},2}+
    \mathfrak{ar}_{\{1,2\},2}\mathfrak{ar}_{\{1,3\},1}+\mathfrak{ar}_{\{1,3\},1}\mathfrak{ar}_{\{2,3\},3},
    \end{array}
    \]
    and
    \[
    \begin{array}{rcl}
    \#\cost^{\neq}(\mathbf{ar})&=&\#\{2\}\setminus\{1\}\mathfrak{ar}_{\{1,2\},1}\mathfrak{ar}_{\{1,3\},3}+
    \#\{3\}\setminus\{2\}\mathfrak{ar}_{\{1,3\},1}\mathfrak{ar}_{\{2,3\},3}\\
&=&\mathfrak{ar}_{\{1,2\},1}\mathfrak{ar}_{\{1,3\},3}+
   \mathfrak{ar}_{\{1,3\},1}\mathfrak{ar}_{\{2,3\},3}.
    \end{array}
    \]
    We have also $K_{\mathbf m,\mathbf{ar}_2}= K_{\mathbf m,\mathbf{ar}_3}=(\{1,2\},\{3,4\},\{5,6\})$.\\
    Finally the two coefficients are  $\mathbf N(\mathbf{ar}_2)=1$ and $\mathbf N(\mathbf{ar}_3)=4$.
    Hence,
    \[
\Pf 2\mathcal A^{6}[\{1,2,3,4\},\{1,2,5,6\},\{3,4,5,6\}]=
\big(1-4\big)\Pf 2\mathcal A^{6}[\{1,2\},\{3,4\},\{5,6\}]=-3
    \]
    because $\Pf 2\mathcal A^{6}[\{1,2\},\{3,4\},\{5,6\}]=\mathcal A^{6}_{1,2,3,4,5,6}=1$.
\end{example}


\section{Exact values of $\Pf m\mathcal A^{mk}$\label{sec_algo}}
\subsection{The cases $k\leq 3$\label{sec_kleq3}}
Let ${\mathbf c}\in \LS(m,2)$. The conditions on the lines and the columns force the existence of $S\in\binom{\{1,\dots,2m\}}m$ such that ${\mathbf c}=\begin{pmatrix} S&\{1,\dots, 2m\}\setminus S\\ 
\{1,\dots, 2m\}\setminus S&S\end{pmatrix}$ and any array under this form is a \semlat square. It follows that the set $\LS(m,2)$ is in bijection with $\binom{\{1,\dots,2m\}}m$. Hence $\#\LS(m,2)=\binom{2m}m$. Furthermore, for any ${\mathbf c}\in\LS(m,2)$, we observe that $\sigma^{i,-}_{\mathbf c}=\sigma^{-,i}_{\mathbf c}$ for each $i=1,2$ and then we have $\varepsilon({\mathbf c})=\varepsilon(\sigma^{(1,-)}_{\mathbf c})^2\varepsilon(\sigma^{(2,-)}_{\mathbf c})^2=1$. In other words $\LS(m,2)=\ELS(m,2)$. So we have
\begin{equation}
\Pf m\mathcal A^{2m}=\frac12\els(m,2)=\frac12\binom{2m}m=\binom{2m-1}{m}.
\end{equation}
\begin{example}\label{ex:22}
There are $3=\binom32$ normalized $(2,2)$-\semlat squares :
\[
\begin{pmatrix}
\{1,2\}&\{3,4\}\\\{3,4\}&\{1,2\}
\end{pmatrix}, 
\begin{pmatrix}
\{1,3\}&\{2,4\}\\\{2,4\}&\{1,3\}
\end{pmatrix}, 
\begin{pmatrix}
\{1,4\}&\{2,3\}\\\{2,3\}&\{1,4\}
\end{pmatrix}.
\]
Each of them is even.
\end{example}
Suppose now $k=3$. If $m$ is odd then $\Pf m \mathcal A^{3m}=0$ by Remark \ref{rem:ends}.
Assume $m$ even. By Theorem~\ref{thm_AT2CT}, we have
\begin{equation}
\begin{array}{rcl}
\Pf m\mathcal A^{3m}&=&\frac{1}6\displaystyle\CT\frac{\det X^{3m}}{\prod_{i,j}x_{i,j}^m}\\&=&\displaystyle \frac{1}6\sum_{\sigma_1,\dots,\sigma_{3m}\in\S_3}\prod_{i=a}^{3m}\varepsilon(\sigma_a)\CT\prod_{i,j=1}^{3}x_{i,j}^{\#\{b:\sigma_b(i)=j\}-m}\\
&=&\displaystyle\frac{1}6\sum_{v}\binom{3m}{v}\prod_{\sigma\in\S_3}\varepsilon(\sigma)^{v_\sigma}.
    \end{array}
\end{equation}
where the last sum is over the set $\mathcal T(m,3)=\{ v=(v_\sigma)_\sigma\in\mathbb N^{\S_3}:\sum_{\sigma}v_\sigma\sigma=mU\}$ and $\binom{3m}{v}=\frac{(3m)!}{\prod_\sigma v_\sigma!}$.\\
Let $\mathbf v\in\mathcal T(m,3)$. We have the following equality
\begin{equation}
\begin{pmatrix}
v_{\mathrm{id}}+v_{(2\ 3)}&v_{(1\ 2)}+v_{(1\ 2\ 3)}&v_{(1\ 3)}+v_{(1\ 3\ 2)}\\
v_{(1\ 2)}+v_{(1\ 3\ 2)}&v_{\mathrm{id}}+v_{(1\ 3)}&v_{(2\ 3)}+v_{(1\ 2\ 3)}\\
v_{(1\ 3)}+v_{(1\ 2\ 3)}&v_{(2\ 3)}+v_{(1\ 3\ 2)}&v_{\mathrm{id}}+v_{(1\ 2)}
\end{pmatrix}=\begin{pmatrix}m&m&m\\m&m&m\\m&m&m\end{pmatrix}
\end{equation}
This implies $v_{(1\ 2)}=v_{(1\ 3)}=v_{(2\ 3)}=m-v_{\mathrm{id}}$ and $v_{(1\ 2\ 3)}=v_{(1\ 3\ 2)}=v_{\mathrm{id}}$. Hence,
\begin{equation}
    \mathcal T(m,3)=\{v\in \mathbb N^{\S_3}:v_{\mathrm{id}}=v_{(123)}=v_{(132)}=m-v_{(12)}=m-v_{(13)}=m-v_{(23)}\}.
\end{equation}
This means that an element $v$ of $\mathcal T(m,3)$ is characterized by a unique parameter $a=v_{\mathrm{id}}\in\{0,\dots,m\}$. We deduce that
\begin{equation}
\Pf m\mathcal A^{3m}=\frac{(-1)^m}6\sum_{a=0}^m(-1)^a\binom{3m}{a,a,a,m-a,m-a,m-a}=
\frac{(-1)^m}6\frac{(3m)!}{(m!)^3}\sum_{a=0}^m(-1)^a\binom{m}{a}^3.
\end{equation}
By Dixon's identity \cite{Dixon}, the last sum is 
$(-1)^{m/2}\frac{(3m/2)!}{((m/2)!)^3}$. In conclusion, we have
\begin{equation}
\Pf m\left(\mathcal A^{3m}\right)
=\frac{(-1)^{m/2}}{6}\,\frac{(3m)!}{(m!)^3}\,
\frac{(3m/2)!}{\big((m/2)!\big)^3}.
\end{equation}

\subsection{Computing using Laplace expansion, general principle}
The algorithm for computing the hyperpfaffian $\Pf m \mathcal A^{mk}$ relies on the Laplace expansion formula (Theorem \ref{Laplace}). We recursively compute the hyperpfaffian minor $\Pf m \mathcal A^{mk}[I]$, where $I=(I^{(1)},\dots,I^{(k)})$ ranges over $k$-tuples of subsets of $\{1,\dots,mk\}$ of size $\ell m$ for a \emph{``well chosen''} $\ell\in\{1,\dots,k-1\}$.
 By storing previously computed hyperpfaffian minors and exploiting certain invariance properties to avoid redundant computations, this formula makes it possible to compute the few initial cases that are collected in Table \ref{tab_pfa}. However, the algorithm suffers from high memory requirements and rapidly becomes inefficient as either $m$ or $k$ increases.

Among all the splitting strategies we have considered, the one that first considers minors with $\ell = \lfloor \frac k2\rfloor$ and $\ell'=k-\ell$, and then recursively computes each minor using the special case of the expansion along the first block (Corollary \ref{cor:firstblock}), turned out to be the most efficient. Indeed, splitting the problem in half at each step generates a very large number of cases to explore.
This strategy has a second advantage: it allows us to test  the positivie duality property (Definition \ref{ConjSquares}) simultaneously with the computation.

Nevertheless, given the huge number of cases to be explored at each step, we need to apply certain criteria to avoid computing cases with zero contribution and to group together cases whose equality can be established in advance. According to Theorem~\ref{theo_minmatchclasspfaf}, one has only to compute the hyperpfaffian minors under the form $\Pf m\mathcal A^{mk}[K_{\mathbf m}]$ where $\mathbf m$ is a distribution vector.
The algorithm is the following:
\begin{enumerate}
\item Set $\ell=\lfloor\frac k2\rfloor$.
\item Apply Theorem \ref{theo_minmatchclasspfaf} in order to reduce the computation to the computation of a list of hyperpfaffian minors of size $\ell$ and $k-\ell$.
\item Compute each hyperpfaffian minor of this list by applying recursively Theorem \ref{theo_pfKm}.
\end{enumerate}
The algorithm was initially prototyped in Maple and Python. These implementations allowed us to compute the first cases.

 We then used an AI tool (Claude 5.5) to optimize the programs in C. We checked that the resulting implementations produced the same outputs on all previously computed cases.

This enabled us to tackle larger instances, such as $(k=7)$ and $(m=2)$, which were computed in less than one hour on a machine equipped with a 12-core processor and 62 GiB of RAM (50 GiB available at the time of the computation). It is worth noting that recent progress has been made in computing the Alon--Tarsi constant (i.e., the case $m=1$). In the AI assisted non-refered preprint \cite{Juenemann}, the Alon--Tarsi constant is reported up to order $k=16$. It would be interesting to investigate how these methods could be generalized to the cases $m>1$.
\section{Conclusion\label{sec_conclusion}}
The aim of this paper was to define and study (generalized) hyperpfaffians, which are invariant polynomials of antisymmetric tensors. In particular, we investigated their connection with the Alon--Tarsi conjecture and proposed a generalization of this conjecture.

The main advantage of this generalization is that it adds a new dimension to the table of values. This makes it possible to obtain certain partial results by fixing $k$ and varying $m$ (for instance, when $k=4$). We hope that this approach will eventually enable us to uncover new structural combinatorial properties arising in the computation of the generalized Alon--Tarsi constant.

A second advantage of using hyperpfaffians in this context is that they provide a link to problems in algebra and representation theory.
 The forms $\Omega_m$ are, up to the choice of basis, the coordinates of $\Lambda^{m}V$  (with $\dim V=mk$) inside the Grassmann algebra $\Lambda^\bullet V=\bigoplus_{p=0}^{mk}\Lambda^pV$, and the Laplace expansion is a Pl\"ucker-type relation \cite{GriffithsHarris1978,HodgePedoe1947,Jacobi1841,Plucker1865}.
Two facts suggest a representation-theoretic reformulation.
First, the Hodge star $\star$ on $\Lambda^{\bullet}V$ satisfies $\star(g\beta)=\det(g)\,g^{-T}\star\beta$, and Jacobi's complementary-minor identity reflects the isomorphism $\mathrm{Gr}(\ell m,mk)\cong\mathrm{Gr}(mk-\ell m,mk)$. For 
$\ell=k/2$, the self-duality $\star^{\otimes k}\Omega_m^{\frac k2}=\Omega_m^{\frac k2}$, which is equivalent to the positive duality property, would relate the two sides of the Laplace expansion in small cases.
Second, $\Pf{m}$ spans an $\mathrm{SL}_{mk}$-invariant in a symmetric or exterior power of $\Lambda^{\ell m}V$, so by $(\mathrm{GL}_{mk},\mathrm{GL}_k)$-Howe duality \cite{Howe1989,Howe1995} (see also \cite{KumarLandsberg2015}) its non-vanishing becomes the question of whether certain rectangular plethysm coefficients are non-zero:
\begin{equation}
\bigl[\mathrm{Sym}^k(\Lambda^{\ell m}V)\bigr]^{\mathrm{SL}_{km}}\ \text{or}\ \bigl[\Lambda^k(\Lambda^{\ell m}V)\bigr]^{\mathrm{SL}_{km}}.
\end{equation}
If $k$ is even then let $x=\Omega_m^{k/2}\in W=(\Lambda^{\frac{mk}2}V)^{\otimes k}$, a real tensor whose coordinates on the orthonormal basis $\omega_I$ are, up to the factor $(k/2)!$, the minors $\Pf{m}(\mathcal A^{mk}[I])$.
The Hodge star $\star$ sends $e_J$ to $\pm e_{\overline J}$, so $\star^{\otimes k}$ is an orthogonal involution-up-to-sign of $W$, and the Laplace expansion~\eqref{eq:ATLaplace} reads, up to the factor $(k/2)!^{-2}$,
\[
\binom{k}{k/2}\Pf{m}(\mathcal A^{mk})\;\propto\;\langle x,\star^{\otimes k}x\rangle ,
\qquad
\sum_I\Pf{m}(\mathcal A^{mk}[I])^2\;\propto\;\|x\|^2 .
\]
By the Cauchy--Schwarz inequality, $\langle x,\star^{\otimes k}x\rangle\le\|x\|\,\|\star^{\otimes k}x\|=\|x\|^2$, with equality if and only if $\star^{\otimes k}x=x$.
Hence the Laplace sum is always bounded by $\sum_I\Pf{m}(\mathcal A^{mk}[I])^2$, and the positive duality property (each term equals $\Pf{m}(\mathcal A^{mk}[I])^2$) is exactly the equality case, i.e.\ the self-duality $\star^{\otimes k}\Omega_m^{k/2}=\Omega_m^{k/2}$.
Nevertheless, the hope that reformulating the problem in algebraic terms might lead to a proof of the Alon--Tarsy conjecture seems illusory, since this reformulation connects it to problems that are themselves known to be extremely difficult, such as the computation of plethysm coefficients. A reasonable strategy would be to explore combinatorial properties (such as those highlighted in Section \ref{sec_combi}), while keeping representation theory as a guiding principle. Indeed, combinatorics allows for more precise calculations, but the risk is to get lost in the abundance of technical details. The idea would be to continuously update a dictionary between representation theory and combinatorial properties observed in that context.

Finally, another direction for future research concerns, of course, the generalization of Zappa's conjecture. Theorem~\ref{thm_AT2CT} expresses $\els(m,k)-\ols(m,k)$ as a constant term.
This suggests that a diagonal analogue holds for the generalized Zappa constant:
\begin{equation}\label{eq_CTZappa}
	\nels^{diag}(m,k)-\nols^{diag}(m,k)\;=\;\frac{(-1)^{m\binom k2}}{(k-1)!}\CT\ \det(X)^{mk-1}\prod_{i}x_{ii}^{-(m-1)}\prod_{i\ne j}x_{ij}^{-m}.
\end{equation}
The proof of this equality is very close to that of Theorem \ref{thm_AT2CT}. Its interest lies in its connection with other combinatorial and algebraic objects. For instance, this generalized Zappa constant can be related to a mixed hyperpfaffian, a polynomial defined in the Grassmann algebra by replacing the power  $\Omega_m(M)^n$ in \eqref{eq_hypfafalt} by a product $\Omega_m(M_1)\cdots\Omega_m(M_n)$. In fact, expressing this constant in terms of a hyperpfaffian establishes a connection between the combinatorics of \semlat squares and representation theory.

\section*{Acknowledgments}
The authors are grateful to Nils Juenemann bringing to our attention the gap in Zappa's proof, that fails for $m=12$, and  providing the counterexample in Example~\ref{ex_counterexGlynn}.
\section*{Declaration on the use of AI}
The authors designed the algorithms and wrote the first implementations in Maple and Python.
An AI tool (Claude, Anthropic) was used to translate these programs into optimized C code.
The optimized programs reproduce the values obtained with the original implementations. 
We reverse-engineered the code generated by Claude in order to verify its correctness more deeply. Our discussions with Claude, aimed at understanding the optimizations it had introduced, enabled us to refine the orbit combinatorics and improve the results presented in Section \ref{sec_combi}.

AI was also occasionally used to improve the writing and identify typos. However, it was neither used to structure the paper nor, except in Section \ref{sec_combi} as described above, to guide our research.
The
authors take full responsibility for the content of this paper.


\bibliographystyle{plain}
\bibliography{references}

@article{Abd,
  author  = {Abdesselam, A.},
  title   = {The {Grassmann}-{Berezin} calculus and theorems of the matrix-tree type},
  journal = {Advances in Applied Mathematics},
  volume  = {33},
  number  = {1},
  year    = {2004},
  pages   = {51--70}
}

@article{AT,
  author  = {Alon, N. and Tarsi, M.},
  title   = {Colorings and orientations of graphs},
  journal = {Combinatorica},
  volume  = {12},
  year    = {1992},
  pages   = {125--143}
}

@book{Apostol,
  author    = {Apostol, T. M.},
  title     = {Introduction to Analytic Number Theory},
  publisher = {Springer},
  series    = {Undergraduate Texts in Mathematics},
  year      = {1976},
  note      = {Chapter 7}
}

@article{Barv,
  author  = {Barvinok, A. I.},
  title   = {New algorithms for linear {$k$}-matroid intersection and matroid {$k$}-parity problems},
  journal = {Mathematical Programming},
  volume  = {69},
  year    = {1995},
  pages   = {449--470}
}

@article{Bailey1988,
  author  = {Bailey, R. A.},
  title   = {Semi-{Latin} squares},
  journal = {Journal of Statistical Planning and Inference},
  volume  = {18},
  year    = {1988},
  pages   = {299--312}
}

@article{BBL,
  author  = {Belbachir, H. and Boussicault, A. and Luque, J.-G.},
  title   = {{Hankel} hyperdeterminants, rectangular {Jack} polynomials and even powers of the {Vandermonde}},
  journal = {Journal of Algebra},
  volume  = {320},
  number  = {11},
  year    = {2008},
  pages   = {3911--3925}
}

@book{Berez,
  author    = {Berezin, F. A.},
  title     = {The Method of Second Quantization},
  publisher = {Academic Press},
  year      = {1966}
}

@article{Cay1,
  author  = {Cayley, A.},
  title   = {On the theory of determinants},
  journal = {Transactions of the Cambridge Philosophical Society},
  volume  = {8},
  year    = {1843},
  pages   = {1--16}
}

@article{Cay2,
  author  = {Cayley, A.},
  title   = {M{\'e}moire sur les hyperd{\'e}terminants},
  journal = {Journal f{\"u}r die reine und angewandte Mathematik},
  volume  = {30},
  year    = {1846},
  pages   = {1--37}
}

@article{Cay3,
  author  = {Cayley, A.},
  title   = {On the theory of permutants},
  journal = {Cambridge and Dublin Mathematical Journal},
  volume  = {7},
  year    = {1852},
  pages   = {40--51}
}

@article{Dixon,
  author  = {Dixon, A. C.},
  title   = {On the sum of the cubes of the coefficients in a certain expansion by the binomial theorem},
  journal = {Messenger of Mathematics},
  volume  = {20},
  year    = {1891},
  pages   = {79--80}
}

@article{Dr1,
  author  = {Drisko, A. A.},
  title   = {On the number of even and odd {Latin} squares of order {$p+1$}},
  journal = {Advances in Mathematics},
  volume  = {128},
  year    = {1997},
  pages   = {20--35}
}

@article{Geg,
  author  = {Gegenbauer, L.},
  title   = {{\"U}ber Determinanten h{\"o}heren Ranges},
  journal = {Denkschriften der Kaiserlichen Akademie der Wissenschaften in Wien},
  volume  = {43},
  year    = {1882},
  pages   = {17--32}
}

@article{Ghe,
  author  = {Gherardelli, F.},
  title   = {Osservazioni sugli iperdeterminanti},
  journal = {Istituto Lombardo Accademia di Scienze e Lettere, Rendiconti A},
  volume  = {126},
  year    = {1993},
  pages   = {107--113}
}

@article{Glynn,
  author  = {Glynn, D. G.},
  title   = {The conjectures of {Alon-Tarsi} and {Rota} in dimension prime minus one},
  journal = {SIAM Journal on Discrete Mathematics},
  volume  = {24},
  year    = {2010},
  pages   = {394--399}
}

@misc{IS,
  author       = {Itoh, M. and Shimoyoshi, J.},
  title        = {A condition for the existence of zero coefficients in the powers of the determinant polynomial},
  year         = {2021},
  eprint       = {2104.00838},
  archivePrefix = {arXiv},
  primaryClass = {math.CO}
}

@article{LT,
  author  = {Luque, J.-G. and Thibon, J.-Y.},
  title   = {{Pfaffian} and {Hafnian} identities in shuffle algebras},
  journal = {Advances in Applied Mathematics},
  volume  = {29},
  year    = {2002},
  pages   = {620--646}
}

@article{LT2,
  author  = {Luque, J.-G. and Thibon, J.-Y.},
  title   = {{Hankel} hyperdeterminants and {Selberg} integrals},
  journal = {Journal of Physics A: Mathematical and General},
  volume  = {36},
  year    = {2003},
  pages   = {5267--5292}
}

@phdthesis{Redelmeier,
  author = {Redelmeier, D.},
  title  = {Hyperpfaffians in algebraic combinatorics},
  school = {University of Waterloo},
  year   = {2006}
}

@article{Zappa,
  author  = {Zappa, P.},
  title   = {The {Cayley} determinant of the determinant tensor and the {Alon-Tarsi} conjecture},
  journal = {Advances in Applied Mathematics},
  volume  = {19},
  year    = {1997},
  pages   = {31--44}
}

@article{PreeceFreeman1983,
  author  = {Preece, D. A. and Freeman, G. H.},
  title   = {Semi-{Latin} squares and related designs},
  journal = {Journal of the Royal Statistical Society. Series B (Methodological)},
  volume  = {45},
  year    = {1983},
  pages   = {267--277}
}

@article{StonesWanless2012,
  author  = {Stones, D. S. and Wanless, I. M.},
  title   = {How not to prove the {Alon--Tarsi} conjecture},
  journal = {Nagoya Mathematical Journal},
  volume  = {205},
  year    = {2012},
  pages   = {1--24}
}

@article{Janssen1995,
  author  = {Janssen, J. C. M.},
  title   = {On even and odd {Latin} squares},
  journal = {Journal of Combinatorial Theory, Series A},
  volume  = {69},
  year    = {1995},
  pages   = {173--181}
}

@article{Kimoto2021,
  author  = {Kimoto, K.},
  title   = {Wreath determinants, zonal spherical functions on symmetric groups and the {Alon--Tarsi} conjecture},
  journal = {Ryukyu Mathematical Journal},
  volume  = {34},
  year    = {2021},
  pages   = {5--19}
}

@article{KumarLandsberg2015,
  author  = {Kumar, S. and Landsberg, J. M.},
  title   = {Connections between conjectures of {Alon--Tarsi}, {Hadamard--Howe}, and integrals over the special unitary group},
  journal = {Discrete Mathematics},
  volume  = {338},
  year    = {2015},
  pages   = {1232--1238}
}

@misc{Juenemann,
  title={The {Alon–Tarsi} constants of orders 11 to 16},
  key={hexagon:2611.01511v1},
  howpublished={Hexagon preprint hexagon:2611.01511v1},
  year={2026},
  note={Contributors: Nils Juenemann},
  url={https://hexagonmath.org/2611.01511v1}
}

@article{Howe1989,
  author = {Howe, Roger},
  title = {Remarks on classical invariant theory},
  journal = {Trans. Amer. Math. Soc.},
  volume = {313}, number = {2}, pages = {539--570}, year = {1989}
}

@incollection{Howe1995,
  author = {Howe, Roger},
  title = {Perspectives on invariant theory: {S}chur duality, multiplicity-free actions and beyond},
  booktitle = {The {S}chur Lectures (1992)},
  series = {Israel Math. Conf. Proc.}, volume = {8}, pages = {1--182},
  publisher = {Bar-Ilan Univ.}, year = {1995}
}

@book{HodgePedoe1947,
  author = {Hodge, W. V. D. and Pedoe, D.},
  title = {Methods of Algebraic Geometry. Vol. 1},
  publisher = {Cambridge Univ. Press}, year = {1947}
}

@book{GriffithsHarris1978,
  author = {Griffiths, Phillip and Harris, Joseph},
  title = {Principles of Algebraic Geometry},
  publisher = {Wiley}, year = {1978}
}

@article{Jacobi1841,
  author = {Jacobi, C. G. J.},
  title = {De formatione et proprietatibus determinantium},
  journal = {J. Reine Angew. Math.}, volume = {22}, pages = {285--318}, year = {1841}
}

@article{Plucker1865,
  author = {Pl{\"u}cker, Julius},
  title = {On a new geometry of space},
  journal = {Philos. Trans. R. Soc. Lond.}, volume = {155}, pages = {725--791}, year = {1865}
}

@unpublished{IshikawaZeng2020,
  author  = {Masao Ishikawa and Jiang Zeng},
  title   = {Minor summation formula of hyperpfaffians
             and {S}elberg integrals},
  year    = {2020},
  note    = {arXiv:2008.09776v4 [math.CO]},
  doi     = {10.48550/arXiv.2008.09776},
  url     = {https://arxiv.org/abs/2008.09776v4}
}

@unpublished{AboudLuque2016,
  author  = {Ammar Aboud and Jean-Gabriel Luque},
  title   = {Hyperpfaffians},
  year    = {2016},
  note    = {arXiv:1608.05659 [math.CO]},
  doi     = {10.48550/arXiv.1608.05659},
  url     = {https://arxiv.org/abs/1608.05659}
}

@article{Pfaff1815,
  author  = {Pfaff, Johann Friedrich},
  title   = {Methodus generalis, aequationes differentiarum partialium, nec non aequationes differentiales vulgares, utrasque primi ordinis, inter quotcunque variabiles, complete integrandi},
  journal = {Abhandlungen der K\"oniglichen Akademie der Wissenschaften in Berlin},
  year    = {1818},
  note    = {Mathematische Klasse 1814--1815, pp. 76--136}
}

@book{Lecat1910,
  author    = {Lecat, Maurice},
  title     = {Le{\c c}ons sur la th{\'e}orie des
               d{\'e}terminants {\`a} $n$ dimensions,
               avec applications {\`a} l'alg{\`e}bre,
               {\`a} la g{\'e}om{\'e}trie, etc.},
  publisher = {Ad. Hoste},
  address   = {Gand},
  year      = {1910}
}

@book{Lecat1911,
  author    = {Lecat, Maurice},
  title     = {Histoire de la th{\'e}orie des
               d{\'e}terminants {\`a} plusieurs dimensions :
               depuis les origines jusqu'en 1910},
  publisher = {Ad. Hoste},
  address   = {Gand},
  year      = {1911}
}
\end{document}